\documentclass[abstract = true]{scrartcl}
\usepackage[backend=biber]{biblatex}
\usepackage[a4paper, margin=2.5cm]{geometry}
\usepackage{authblk}
\usepackage{amsmath, amsfonts, amssymb, amsthm, bm, float, mathtools, physics, subcaption}
\usepackage{xcolor, graphicx, caption, subcaption, tabularx}
\usepackage{pgfplots}
\pgfplotsset{compat=1.8}

\usepackage[nokwfunc, algoruled]{algorithm2e}
\usepackage{hyperref, cleveref}

\definecolor{rwth-blue}{RGB}{0, 83, 159} % blue text
\definecolor{rwth-green}{RGB}{153, 204, 0} % green text
\definecolor{rwth-red}{RGB}{204, 0, 0} % red text (used by \alert)

\definecolor{rwth-blue-2}{RGB}{64,127,183}
\definecolor{rwth-blue-3}{RGB}{142,186,229}
\definecolor{rwth-blue-4}{RGB}{199,221,242}
\definecolor{rwth-blue-5}{RGB}{232,241,250}

\definecolor{rwth-petrol}{RGB}{0, 97, 101} % rwth-petrol
\definecolor{rwth-turqis}{RGB}{0, 152, 161} % rwth-turqis
\definecolor{rwth-pink}{RGB}{227, 0, 102} 
\definecolor{rwth-purple}{RGB}{122, 111, 172}

\newcommand{\bbR}{\ensuremath{\mathbb{R}}}

\newcommand{\calF}{\ensuremath{\mathcal{F}}}
\newcommand{\calG}{\ensuremath{\mathcal{G}}}

\renewcommand{\abs}[1]{\ensuremath{|#1|}}
\renewcommand{\norm}[1]{\ensuremath{\left\|#1\right\|}}
\newcommand{\ct}[1]{\ensuremath{\mathrm{#1}}}
\newcommand{\numeu}{\ct{Eu}}
\newcommand{\reciprocal}[1]{\ensuremath{\frac{1}{#1}}}
\newcommand{\onehalf}{\reciprocal{2}}
\newcommand{\pdeparam}{\ensuremath{\beta}}
\DeclareMathOperator*{\argmin}{arg\,min}

\DeclareMathOperator{\divv}{div}

\DeclareMathOperator{\oproj}{oproj}

\newcommand{\AD}{AD }

\theoremstyle{plain}

\theoremstyle{definition}

\newtheorem{definition}{Definition}[section]

\theoremstyle{remark}

\title{Numerical Sensitivities for Supersonic Flows Around Blunt Bodies}
\date{}

\author[1]{Alexander Fleming}
\author[2]{Michael Herty}
\author[3]{Soji Jacob}
\author[3]{Dominik Krug}
\author[2]{Matthias Meinke}
\author[2]{Siegfried Müller}
\author[1]{Uwe Naumann}
\author[3]{Wolfgang Schröder}

\affil[1]{
  RWTH Aachen University, Informatik 12: STCE
  Seffenter Weg 23, D-52074 Aachen, Germany
}
\affil[2]{
  RWTH Aachen University, Lehrstuhl für Numerische Mathematik, Institut für Geometrie und Praktische Mathematik, 
  Im Süsterfeld 2, D-52072 Aachen, Germany
}
\affil[3]{
  RWTH Aachen University, Institute of Aerodynamics and Chair of Fluid Mechanics, 
  Wüllnerstr. 5a, D-52062 Aachen, Germany
}

\begin{document}

\maketitle
\begin{abstract}
  We continue the development of an algorithmic differentiation framework for computing the parameter sensitivities of solutions to hyperbolic partial differential equations.
  The main difficulty (and source of interest) remains the fact that these solutions can develop shocks even when the initial data is smooth; the simple application of algorithmic differentiation to numerical solvers for hyperbolic PDEs cannot capture this behavior.
  This difficulty is resolved for (systems of) quasi one-dimensional hyperbolic PDEs by applying the calculus of generalized tangent vectors, which explicity includes the position of shocks and their dependence on parameters.
  In this work, we extend the existing methods to a fully two-dimensional stationary flow governed by the inviscid Euler equations and show that the computed sensitivities exhibit the expected second-order accuracy. 
  We combine the computation of generalized tangent vectors with both a simple and a state-of-the-art finite volume solver to show that the method does not depend on a specific solver implementation.
\end{abstract}

\section{Introduction}
We are interested in developing an algorithmic differentiation (\AD) framework that can compute the sensitivities of solutions to multi-dimensional hyperbolic flow problems to the parameters that describe the flow.
In particular, we are interested in including the information about possible shocks in the flow in the computation of these sensitivities.
% These may be, for example, the initial flow conditions, fluid properties, or admissible controls (if the fluid flow is part of a larger optimal control problem).
Including this information is relevant, for instance, in the analysis of flows that are described by the Euler or Navier-Stokes equations, such as external trans- or supersonic flows over aircraft or internal flows through their engine intakes that can exhibit such shocks.
Given a design parameter and an objective function, this framework would allow for information about these shocks to be included in the computed sensitivity of the objective.

% Solutions to the equations of magnetohydrodynamics can also exhibit shocks and discontinuous behavior, e.g., the impact of the solar wind on the Earth's magnetosphere. 
% A possible application is in Bayesian inversion of two-dimensional observations of distant objects to recreate their three-dimensional behavior.

The foundation of this \AD framework was proposed for one-dimensional scalar conservation laws in \cite{hertyAlgorithmicDifferentiationHyperbolic2021} and thoroughly described for quasi one-dimensional problems in \cite{huserDiscreteTangentAdjoint2022}. 
In this work, we will extend the development of this framework to the fully two-dimensional system of conservation laws in a steady state \eqref{eq:conservation-law-general}.
We will focus on the computation of the sensitivity of the solution to the system, $u \in \bbR^{n_u}$, to the parameters $\pdeparam \in \bbR^{n_\pdeparam}$.
% In service of the continued development of this framework, which was proposed for a one-dimensional scalar conservation law in \cite{hertyAlgorithmicDifferentiationHyperbolic2021} and thoroughly described for quasi-one dimensional problems in \cite{huserDiscreteTangentAdjoint2022}, we are interested in the system \eqref{eq:conservation-law-general} and the sensitivity of its solution $u(x; \pdeparam) \in \bbR^{n_u}$ to the parameters $\pdeparam$.
\begin{equation}
	\label{eq:conservation-law-general}
	\divv_x \calF(u(x; \pdeparam)) = 0 \quad \calF:\bbR^{n_u}\times\bbR^{d}\mapsto\bbR^{n_u\times d},\, x\in\Omega\subset\bbR^d,\,\pdeparam\in\bbR^{n_\pdeparam}
\end{equation}
We additionally require that $\calF$ is twice continuously differentiable.

%For the cases $d=1,2,3$, we will write the columns of the matrix as
%\begin{equation*}
%	\calF(u) = \begin{pmatrix} F(u) & G(u) & H(u) \end{pmatrix}
%\end{equation*}
%which simplifies the notation for the numerical solution of \eqref{eq:conservation-law-general} and the local coordinate transformation in \Cref{def:shock-normal-coordinates}.
There is an ever-growing body of work in the analytical and numerical study of the sensitivity of $u$ to $\pdeparam$ in the spatially one-dimensional case ($d=1$) and scalar two-dimensional case ($n_u=1, d=2$), see, for example, \cite{bianchiniShiftDifferentiabilityFlow2000, bressanVariationalCalculusDiscontinuous1995, hertyNumericalMethodComputation2016,lecarosControl2DScalar2015, ulbrichSensitivityAdjointCalculus2002}. 
It has already been shown that the evolution operator for a time-dependent conservation law $S_t:u_0(\cdot)\mapsto u(t, \cdot) = S_tu_0(\cdot)$ is non-differentiable in $L_1$ \cite{bressanVariationalCalculusDiscontinuous1995}.
Therefore, we will rely on the theoretical calculus developed in that same work \cite{bressanVariationalCalculusDiscontinuous1995}, which proposes a generalized derivative structure for the first-order sensitivities of $S_tu_0(\cdot)$ with respect to $u_0$.
The initial data $u_0$ is assumed to be piecewise Lipschitz continuous and contain finitely many discontinuities.
The generalized tangent vectors to the solution $S_tu_0$ contain information about both the shift in the value of $S_tu_0$ and the shift of the location of discontinuities in $S_tu_0$.
In this work, we will restrict ourselves to the computation of the generalized tangent vectors to the solution of steady-state sensitivities of \eqref{eq:conservation-law-general}. 
This will be accomplished by demonstrating that the numerical techniques for computing tangent vectors can be extended from an unsteady, one-dimensional scalar problem to a two-dimensional, steady-state, vector-valued problem.
We also posit that the continued development of numerical methods for time-dependent or three-dimensional problems is possible by continuing to extend the algorithms developed in this work.

The existing procedures for computing generalized tangent vectors in the quasi one-dimensional case augment the application of black-box \AD to a computer program that evaluates $S_tu_0(\cdot; \pdeparam)$ with additional logic that correctly incorporates shock location information.
Black-box \AD \cite{griewankEvaluatingDerivativesPrinciples2008, naumannArtDifferentiatingComputer2011} transforms a numerical computer program (the ``primal") into one that evaluates both the primal and its directional derivative(s).
This can be done by, e.g., operator overloading or source transformation.
Both techniques assume that the input numerical computer program is classically differentiable at every point in its domain. 
Given a program that evaluates $y=f(x), f:\bbR^n\to\bbR^m$, applying tangent mode \AD to compute the tangent of $f$ in the direction $\dot{x}$ yields
\begin{equation}
	\label{eq:ad-forward-example}
		y = f(x)\qquad	\dot{y} = \nabla f(x)\,\dot{x}
\end{equation}
Applying adjoint mode \AD to that same program to compute the cotangent of $f$ in the adjoint direction $\bar{y}$, which is preferable if $m > n$, yields
\begin{equation}
	\label{eq:ad-reverse-example}
		y = f(x) \qquad \bar{x} = \bar{y}\,\nabla f(x)
\end{equation}
In both tangent and adjoint mode, the successful application of \AD to a numerical program only depends on the tool chosen to perform the transformation.
Without significant user intervention, none of these tools are able to incorporate information about the differentiability of the input program into the generated derivative code.

Therefore, given that the solution operator $S_t$ is itself nondifferentiable, we know that applying either mode of \AD to a computer program that evaluates $S_tu_0(\cdot; \beta)$ is ill-advised.
Existing techniques for using \AD in other nondifferentiable cases, such as the abs-normal form \cite{griewankStablePiecewiseLinearization2013}, fail to correct the problem that shocks pose for \AD. 

Despite this, \AD tools can be applied to finite-volume and finite-difference solvers without modifying either the tool or the solver, with the caveat that the computed directional derivatives $\dot{u}$ or $\bar{\beta}$ will not be correct.
Previous studies \cite{hertyAlgorithmicDifferentiationHyperbolic2021, huserDiscreteTangentAdjoint2022} propose and analyze a numerical method that correctly combines black-box \AD and the generalized tangent vectors developed in \cite{bressanVariationalCalculusDiscontinuous1995} to produce generalized tangent vectors to $S_tu_0$ by applying \AD to a finite-volume solver for \eqref{eq:conservation-law-general}.
In this work, we extend the existing \AD framework for generalized tangent vectors for $d=2$ and use forward-mode \AD to compute the numerical broad tangent $\dot U$ (see \cite[Chapter 4]{huserDiscreteTangentAdjoint2022}).
We also demonstrate that this extension is solver-agnostic, that is, the particular numerical code used to solve \eqref{eq:conservation-law-general} does not matter as long as an \AD tool can be applied to the solver code.
We will also examine the (approximate) computational costs of this method, should it be embedded in a larger optimization procedure, e.g., shape optimization of an aircraft.

\section{The Bow-Shock Problem}

% We will use the Euler equations as our motivating problem.
The Euler equations (in two space dimensions) model the time evolution of the density, momentum density, and total internal energy density of an inviscid fluid $u=(\rho, \rho v_1, \rho v_2, \rho E)$:
\begin{equation}
	\label{eq:euler-eqns}
	u = \begin{pmatrix}\rho\\ \rho v_x \\ \rho v_y \\ \rho E\end{pmatrix} \quad \calF(u) = \begin{pmatrix}
		\rho v \\
		\rho v\otimes v + P(u) \\
		v(\rho E + P(u))
	\end{pmatrix} \,\overset{\eqref{eq:conservation-law-general}}{\implies}\,
		\divv_x\begin{pmatrix}\rho v_1 & \rho v_2\\
		\rho v_1^2+P & \rho v_1v_2\\
		v_1\rho v_2 & \rho v_2^2 + P\\
		(\rho E+P)v_1 & (\rho E + P)v_2\end{pmatrix} = 0
\end{equation}
The system is closed by using the equation of state for a calorically perfect gas with adiabatic index $\gamma$ (equal to $\frac{7}{5}$ for diatomic gasses):
\begin{equation}
	P(u, \gamma) = (\gamma - 1)\left(\rho E - \frac{\rho\vec{v}\cdot\rho\vec{v}}{2\rho}\right)
\end{equation}
%TODO I want to offset this somehow, but am not sure what block to use
We can choose specific initial data to form the ``bow-shock problem".
At some time $t=0$, $u_0(x; \pdeparam) = u_\infty$.
In order to create the detached bow-shock, the Mach number of the incoming flow must be larger than $1$.
The specific values of $u_\infty$ are controlled by $\beta$, a set of parameters.
This flow impacts a blunt body centered at $x = 0$ with radius $R_b$, and a bow-shock will form upstream of the body.
Eventually, the system will reach a steady state where $u(x;\pdeparam)$ solves \eqref{eq:conservation-law-general}.
We can emulate this process to solve the bow-shock problem by changing \eqref{eq:conservation-law-general} back into a time-dependent form
\begin{equation}
	\label{eq:conservation-law-general-unsteady}
	\begin{aligned}
		\partial_t u(t,x;\pdeparam) + \divv_x \calF(u(t, x; \pdeparam)) &= 0 \\
		u(0,x;\pdeparam) &= u_0(x;\pdeparam)
	\end{aligned}
\end{equation}
and treating the time variable $t$ as a relaxation parameter.
Eventually, the transient system will reach a state that solves \eqref{eq:conservation-law-general}.
We will then apply the generalized differential calculus developed by Bressan \cite{bressanVariationalCalculusDiscontinuous1995} to find a first-order variation in $u(x; \pdeparam)$ with respect to $\pdeparam$.
% TODO align the subfigures to the top, increase font sizes, etc
% TODO if someone suggests I put these into the same plot I will do mass violence
\begin{figure}[H]
	\centering
	\begin{subfigure}{0.475\textwidth}
		\includegraphics[width=\textwidth]{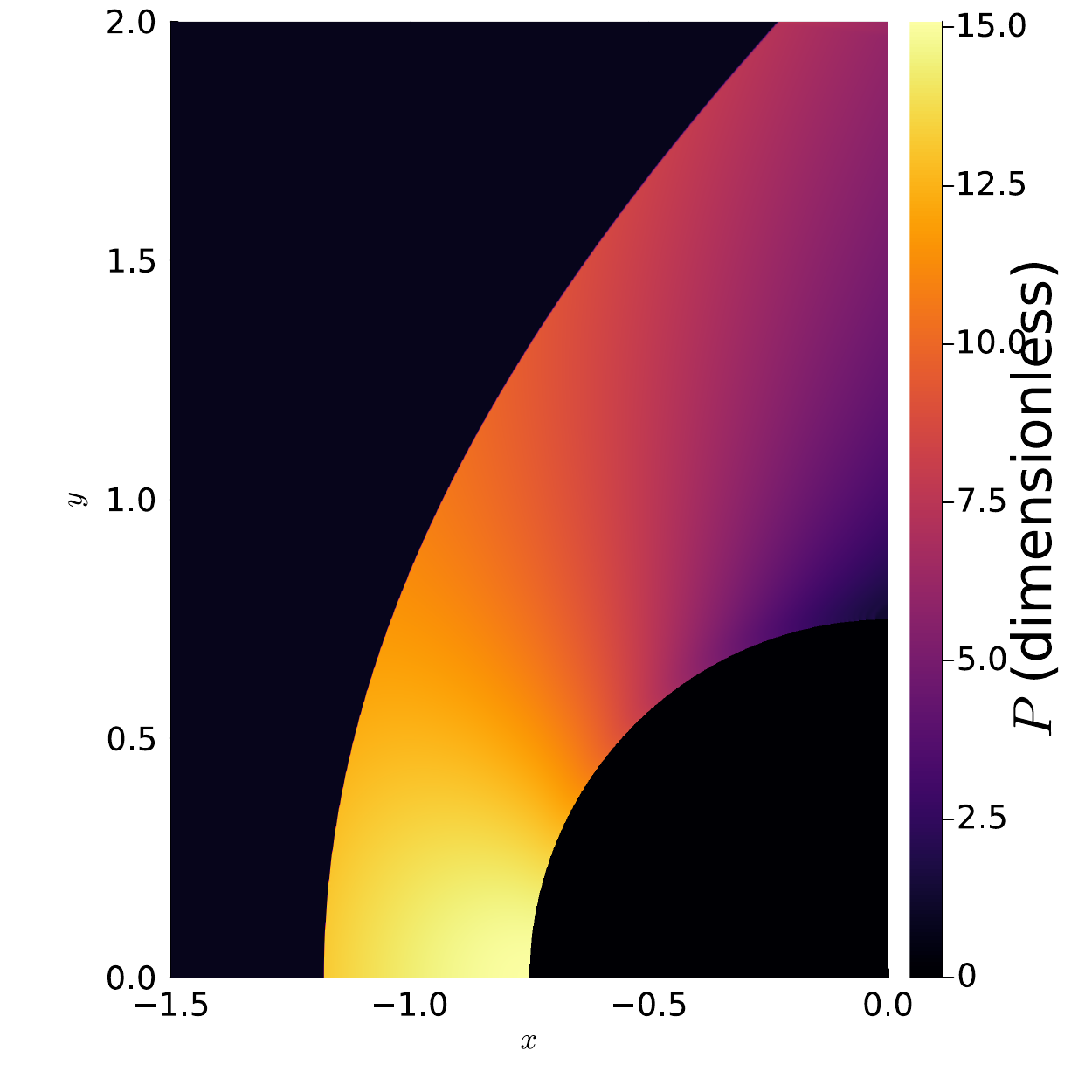}
    \caption{The pressure field $P(u(x; \pdeparam))$. The detached strong shock is clearly visible.}
	\end{subfigure}
	\hfill
	\begin{subfigure}{0.475\textwidth}
    \centering
		\includegraphics[width=0.8\textwidth]{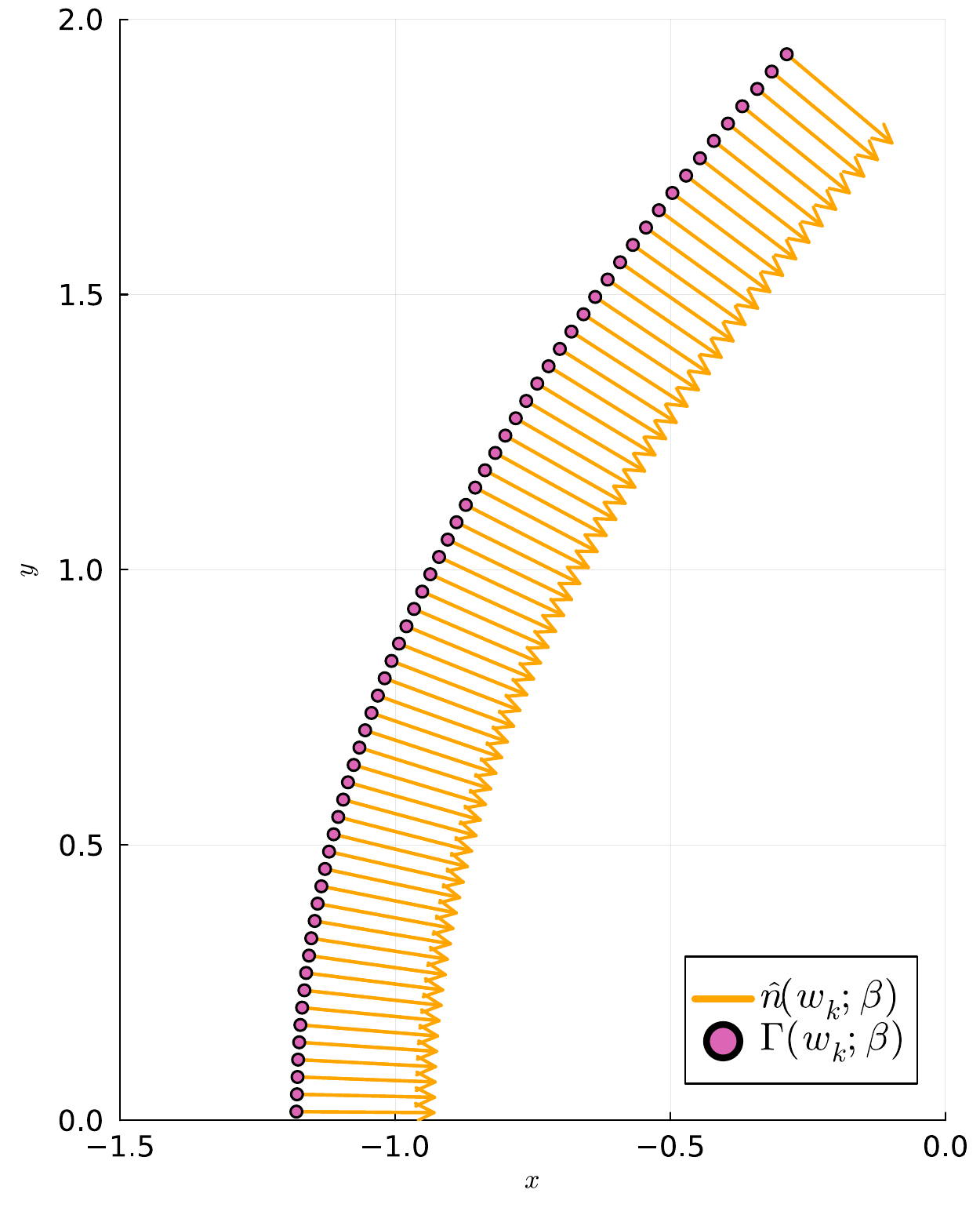}
		\caption{The shock front $\Gamma(w;\pdeparam)$ and its normal vectors $\hat{n}(w; \pdeparam)$, which have been extracted from the solution $u(x; \pdeparam)$ using \Cref{alg:canny-rh-filter}.}
		\label{fig:bow-shock-example-shock-front}
	\end{subfigure}
	\caption{Results of numerically solving the bow-shock problem with a free-stream Mach number $M_\infty=4.0$.
  This simulation was completed with $N_x = 1440\times N_y = 1920$ Cartesian grid cells.
  The surface of the body was rasterized into this grid.}
	\label{fig:bow-shock-example}
\end{figure}

\section{Generalized Tangent Vectors}
Solutions to the system of conservation laws \eqref{eq:conservation-law-general} are not necessarily continuous.
In spite of this fact, one may be tempted to compute the sensitivity of the solution $u(x; \pdeparam)$ to \eqref{eq:conservation-law-general} with respect to the parameter $\pdeparam$ in some direction $\dot\pdeparam$ by directly evaluating the limit
\begin{equation}
	\label{eq:bad-gtv-limit}
	\dot{u}(x; \pdeparam, \dot{\pdeparam}) = \lim_{\varepsilon\to0}\reciprocal{\varepsilon}\left(u(x; \pdeparam + \varepsilon\dot{\pdeparam})-u(x; \pdeparam)\right)
\end{equation}
The position of any discontinuities in $u(x; \pdeparam)$ may depend on the parameter $\pdeparam$, which means that the previous limit does not yield a function in $L_1$ because it is possible to choose a point $x$ located between the positions of the discontinuities at $\pdeparam$ and $\pdeparam + \varepsilon\dot{\pdeparam}$ where the limit does not converge. 

If $u(x; \pdeparam)$ is piecewise Lipschitz continuous in $x$ when $x$ is not coincident with any discontinuity in $u$, we can try to circumvent the need to evaluate the previous limit directly.
Instead, we can compute the tangent of each ``piece" of $u$ individually, and then combine the derivatives of each piece of $u$ into a piecewise ``broad tangent" of $u$.
\begin{equation}
	u(x; \pdeparam) = \begin{cases} 
    u_1(x; \pdeparam) & x\in\Omega_1\\
    u_2(x; \pdeparam) & x\in\Omega_2 \\ 
    \ldots & \ldots \\ 
    u_k(x; \pdeparam) & x\in\Omega_k 
\end{cases} 
	\implies \dot{u}_{\mathrm{broad}}(x; \pdeparam,\dot\pdeparam) = \begin{cases} \dot{u}_1(x; \pdeparam, \dot{\pdeparam}) & x\in\Omega_1\\ \dot{u}_2(x; \pdeparam, \dot{\pdeparam}) & x\in\Omega_2 \\ \ldots & \ldots \\ \dot{u}_k(x; \pdeparam, \dot{\pdeparam}) & x\in\Omega_k \end{cases}
	\label{eq:broad-tangent}
\end{equation}
Using $\dot{u}_{\mathrm{broad}}$ to compute an expansion of $u(x; \pdeparam)$ about $\pdeparam$ does not yield a second-order accurate expansion \cite{bressanVariationalCalculusDiscontinuous1995, hertyAlgorithmicDifferentiationHyperbolic2021}:
\begin{equation}
	\norm{u(\cdot; \pdeparam+\dot{\pdeparam}) - \left(u(\cdot; \pdeparam) + \dot{u}_{\mathrm{broad}}(\cdot; \pdeparam, \dot{\pdeparam})\right)}_{L_1} = \mathcal{O}(\abs{\dot{\pdeparam}})
	\label{eq:bad-taylor-expansion}
\end{equation}
Bressan et al. developed a nonlinear variational calculus for solutions of conservation laws in \cite{bressanVariationalCalculusDiscontinuous1995} that solves this problem by including the dependence of the location of the boundaries of $\Omega_k$, which correspond with discontinuities in $u(x; \pdeparam)$, on $\pdeparam$ alongside the broad tangent.
This calculus was developed for conservation laws in one space dimension in the time-dependent setting.
The error between $u(x; \pdeparam+\dot{\pdeparam})$ and the nonlinear generalized tangent expansion
\begin{equation}
	\label{eq:good-taylor-expansion}
	\norm{u(\cdot; \pdeparam+\dot{\pdeparam}) - \left(u(\cdot; \pdeparam) + \dot{u}_{\mathrm{gtv}}(\cdot; \pdeparam, \dot{\pdeparam})\right)}_{L_1} = \mathcal{O}(\abs{\dot{\pdeparam}}^2)
\end{equation}
converges to $0$ as $\dot{\pdeparam}\to0$ with order $\mathcal{O}(\abs{\dot{\pdeparam}}^2)$ \cite{bressanHyperbolicConservationLaws2013}.
This process of computing a ``broad" tangent to $u$ and then separately considering the shift in the discontinuity can be repeated for any solution $u$ to the conservation law \eqref{eq:conservation-law-general}, as long as $u$ is piecewise Lipschitz and has bounded variation.

\subsection{Generalized Tangent Vectors in Higher Space Dimensions}
In higher space dimensions ($d>1$), discontinuities in the solution to \eqref{eq:conservation-law-general} are across surfaces with dimension $d-1$ rather than at single values in $\bbR$. 
% TODO vocabulary
\begin{definition}[Shock Surface]
	\label{def:shock-surface}
	A shock surface $\Gamma(w)\colon\bbR^{d-1}\mapsto\bbR^{d}$ is a parametric surface of order $d-1$ parameterized by $w\in\bbR^{d-1}$. $\Gamma(w)$ has the unit normal vector $\hat{n}(w)\in\bbR^d$ and $d-1$ mutually orthogonal tangent vectors $\hat{t}_k(w)\in\bbR^d$. 
	
	%A valid shock surface $\Gamma(w)$ is locally smooth\footnote{is this appropriate?}, and given the solution $u$ to \eqref{eq:conservation-law-general}, the Rankine-Hugoniot conditions \eqref{eq:rankine-hugoniot} are satisfied at every point on $\Gamma$.
\end{definition}
% The Rankine-Hugoniot conditions \eqref{eq:rh-averaged-jacobian} describe an implicit relationship between the solution immediately on either side of the shock and the propagation speed of the shock in each of the coordinate directions. In order to compute the shock sensitivities $\dot{\gamma}(w;\pdeparam,\dot\pdeparam)$, it proves to be more convenient to switch from the
Shocks propagate along their unit normal vector $\hat{n}(w)$, so it is convenient to switch to a coordinate system normal to the shock before extending the one-dimensional analysis in \cite{bressanVariationalCalculusDiscontinuous1995}.
\begin{definition}[Shock-Normal Coordinates]
	\label{def:shock-normal-coordinates}
	At every point on a shock $\Gamma(w)$, its unit normal vector $\hat{n}(w)$ and unit tangent vectors $\hat{t}_k(w)$ form an orthonormal basis for $\bbR^d$.
  The transformation from $x$ to $x_{\hat{n}}$ is given by
	\begin{equation*}
		x_{\hat{n}} = T_{\hat{n}}^{-1}x = \begin{pmatrix}
			\hat{n}_1 & \hat{t}_{1,1} & \ldots & \hat{t}_{d-1,1}\\
			\vdots & & \ddots & \vdots \\
			\hat{n}_d & \hat{t}_{1,d} & \ldots & \hat{t}_{d-1,d}
		\end{pmatrix}^{-1}\cdot x
	\end{equation*}
	Both $u(x)$ and $\calF(u(x))$ can be rewritten in these new coordinates, and will be denoted as $u_{\hat{n}}$ and $\calF_{\hat{n}}$.
  The conservation law \eqref{eq:conservation-law-general} then describes the transport of ``rotated" quantities $u_{\hat{n}}$ according to $\calF_{\hat{n}}$.

%   In up to three dimensions:
%	\begin{equation*}
%		\divv_x\calF_{\hat{n}}(u_{\hat{n}}) = \divv_x
%		\begin{pmatrix} F_{\hat{n}}&G_{\hat{n}}&H_{\hat{n}}\end{pmatrix}= 0
%	\end{equation*}
\end{definition}

The surface $\Gamma$ corresponds to an admissible discontinuity in the solution $u$ to \eqref{eq:conservation-law-general} if the value immediately to the left of $\Gamma$, $u^-$, and the value immediately to the right of $\Gamma$, $u^+$, and the propagation speed of $\Gamma$, $s$, satisfy the Rankine-Hugoniot conditions \eqref{eq:rh-averaged-jacobian} \cite{levequeFiniteVolumeMethods2002}.
The values of $u^\pm$ are the left- and right-sided limits of $u(\Gamma(w);\pdeparam)$:
\begin{equation}
	u^-(w; \pdeparam) = \lim_{s\to0^-}u(\Gamma(w; \pdeparam)+s\hat{n}(w;\pdeparam))\qquad u^+(w;\pdeparam) = \lim_{s\to0^+}u(\Gamma(w;\pdeparam)+s\hat{n}(w; \pdeparam))
	\label{eq:u-plus-minus}
\end{equation}
In shock-normal coordinates, only the first column of the rotated flux function $\mathcal{F}_{\hat{n}}$ is relevant for the following analysis.
For notational convenience, we will write it as $F_{\hat{n}}$.
$u_{\hat{n}}^\pm$ and $s$ must satisfy the following eigenvalue equation for the averaged Jacobian $\mathcal{A}_{F,\hat{n}}$:
\begin{gather}\notag
	\mathcal{A}_{F,\hat{n}}(u_{\hat{n}}^-, u_{\hat{n}}^+) = \int_0^1\nabla_uF_{\hat{n}}(\vartheta u_{\hat{n}}^+ + (1-\vartheta)u_{\hat{n}}^-)\,d\vartheta\\
	\left[F_{\hat{n}}(u_{\hat{n}}^+) - F_{\hat{n}}(u_{\hat{n}}^-)\right] = \mathcal{A}_{F,\hat{n}}(u_{\hat{n}}^-, u_{\hat{n}}^+)\left[u_{\hat{n}}^+-u_{\hat{n}}^-\right] = \lambda_{\mathcal{A}_{F,\hat{n}}, k}\cdot\left[u_{\hat{n}}^+-u_{\hat{n}}^-\right]
	\label{eq:rh-averaged-jacobian}
\end{gather}
The difference $\left[u^+-u^-\right]$, also called the jump in $u$ across $\Gamma$, must be an eigenvector of $\mathcal{A}_F(u^-,u^+)$, and $s$ is its corresponding eigenvalue.
If $\Gamma$ is a discontinuity in the steady-state solution to \eqref{eq:conservation-law-general}, then $\left[u^+-u^-\right]$ must lie in the null space of $\mathcal A$.
For systems of conservation laws, there are at most $n_u$ possible families of discontinuities \cite{bressanHyperbolicConservationLaws2013}.
It is possible to exactly compute the average Jacobian matrix $\mathcal{A}$ and its eigenvectors for some systems of conservation laws.
This was done for the Euler equations \eqref{eq:euler-eqns} in \cite{roeApproximateRiemannSolvers1981}.
When this is not the case, $\mathcal{A}$ and its eigenvectors can be computed numerically.
In both cases, the appropriate eigenvalue-eigenvector pair to choose for the shock speed corresponds to the characteristic family of $F$ associated with the shock $\Gamma$ \cite{huserDiscreteTangentAdjoint2022, roeApproximateRiemannSolvers1981}.
\begin{definition}[Shock Sensitivity]
	\label{prop:shock-sensitivity}
	At every point $\Gamma(w; \pdeparam)$ on a shock surface, perturbations $\dot\pdeparam$ in $\pdeparam$ will shift the point $\Gamma(w;\pdeparam)$ in the direction of the shock normal $\hat{n}(w; \pdeparam)$.
  The magnitude of this shift $\dot\gamma(w;\pdeparam,\dot\pdeparam)$ satisfies the following first-order Taylor expansion:
	\begin{equation}
		\label{eq:shock-sensitivity}
		\begin{aligned}
		\Gamma(w; \pdeparam+\dot{\pdeparam}) &= \Gamma(w; \pdeparam) + \dot{\Gamma}(w; \pdeparam, \dot{\pdeparam}) + \mathcal{O}\left(\norm{\dot{\pdeparam}}^2\right)\\
		&= \Gamma(w; \pdeparam) + \dot{\gamma}(w; \pdeparam, \dot{\pdeparam})\hat{n}(w; \pdeparam) + \mathcal{O}\left(\norm{\dot{\pdeparam}}^2\right)
		\end{aligned}
	\end{equation}
\end{definition}
To compute $\dot{\gamma}(w;\pdeparam,\dot{\pdeparam})$, we will implicitly differentiate the Rankine-Hugoniot relation \eqref{eq:rh-averaged-jacobian} with respect to $\pdeparam$ to find $\dot{\lambda}$.
\begin{equation}
	\dot{\lambda}_{\mathcal{A}_{F, \hat{n}}, k} = \nabla_{u_{\hat{n}}^-}\lambda_{\mathcal{A}_{F, \hat{n}}, k}\cdot\left[\dot{u}_{\hat{n}}^- + \nabla_xu_{\hat{n}}^-\cdot\dot{\gamma}\hat{n}\right] + \nabla_{u_{\hat{n}}^+}\lambda_{\mathcal{A}_{F, \hat{n}}, k}\cdot\left[\dot{u}_{\hat{n}}^+ + \nabla_xu_{\hat{n}}^+\cdot\dot{\gamma}\hat{n}\right]
	\label{eq:implicit-rh-lambda}
\end{equation}
$\nabla_xu^\pm_{\hat{n}}$ are the gradients of $u_{\hat{n}}$ evaluated immediately to the left and right of the shock:
\begin{equation*}
	\nabla_xu^\pm(w; \pdeparam) = \lim_{s\to0^\pm}\nabla_xu_{\hat{n}}(\Gamma(w; \pdeparam)+s\hat{n}(w;\pdeparam))
\end{equation*}
Perturbing $\pdeparam$ does not change the speed of the shock $\lambda_{\mathcal{A}_{F, \hat{n}}}$; the solution $u$ is in a steady state both at $\pdeparam$ and $\pdeparam+\dot\pdeparam$.
Therefore, $\dot{\lambda}_{\mathcal{A}_{F, \hat{n}}}$ must be zero.
% see page 134 in my notebook for dimension check
\begin{equation} 
	0 = \left(\nabla_{u_{\hat{n}}^-}\lambda_{\mathcal{A}_{F, \hat{n}}, k}\cdot\left[\dot{u}_{\hat{n}}^- + \nabla_xu_{\hat{n}}^-\cdot\dot{\gamma}\hat{n}\right] + \nabla_{u_{\hat{n}}^+}\lambda_{\mathcal{A}_{F, \hat{n}}, k}\cdot\left[\dot{u}_{\hat{n}}^+ + \nabla_xu_{\hat{n}}^+\cdot\dot{\gamma}\hat{n}\right]\right) % \cdot \hat{n}(t, w)
	\label{eq:shock-evolution-tangent-steady-state}
\end{equation}
For transient problems, Lecaros and Zuazua give a definition of generalized tangent vectors in multiple dimensions along with evolution equations for these tangent vectors \cite[Definition 4.3]{lecarosControl2DScalar2015}.
We will adapt their formulation to be explicitly for solutions of \eqref{eq:conservation-law-general}.

\begin{definition}[$n$-D Generalized Tangent Vectors]
	\label{prop:nd-gtv}
	Given a shock surface $\Gamma$ and its shock sensitivity $\dot\gamma$, the generalized tangent vector to a solution $u$ of \eqref{eq:conservation-law-general} is the broad tangent of $u$ with respect to $\pdeparam$ plus the jump across the shock $\Delta u(w^\star;\pdeparam)$ shifted by $\dot{\gamma}\hat{n}$:
	\begin{equation}
		\dot{u}_{\mathrm{gtv}}(x; \pdeparam, \dot\pdeparam) = \dot{u}_{\mathrm{broad}}(x; \pdeparam, \dot\pdeparam) + \begin{cases} 
			-\Delta u(w^\star;\pdeparam)\cdot\mathcal X_{\left[0, \dot\gamma(w^\star)\right]}(\norm{\oproj_{\Gamma(w^\star)} x}_2) & \dot\gamma(w^\star) \geq 0 \\
			+\Delta u(w^\star;\pdeparam)\cdot\mathcal X_{\left[\dot\gamma(w^\star), 0\right]}(\norm{\oproj_{\Gamma(w^\star)} x}_2) & \dot\gamma(w^\star) < 0 \\ 
			\end{cases}
			\label{eq:nd-gtv}
	\end{equation}
	with the orthogonal projection of $x$ onto $\Gamma(w)$ given by 
	\begin{equation*}
		\oproj_{\Gamma(w)} x = x - \left\langle x-\Gamma(w), \hat{n}(w)\right\rangle\hat{n(w)}
	\end{equation*}
	and the best choice for $w$ that identifies which shock shift is associated with $x$ given by
	\begin{equation*}
		w^\star \in \argmin_w \norm{\Gamma(w)-\oproj_{\Gamma(w)}{x}}
	\end{equation*}
	It is possible that there are multiple choices of $w^\star$ if $\Gamma(w)$ has nonzero curvature.
  In this case, we pick one of the possible values of $w^\star$ to evaluate \eqref{eq:nd-gtv}.
  Practically, this is not relevant unless $\Gamma$ has significant local curvature or $\dot{\gamma}$ is large enough that the first-order estimate for the shock position \eqref{eq:shock-sensitivity} produces a shock surface that intersects itself or is otherwise no longer valid.
  It is also possible that there are \textit{no} choices for $w^\star$, for example, when $x$ is beyond a shock tip or tail.
  In this case, we simply omit the final term in \eqref{eq:nd-gtv}.
\end{definition}

\section{Numerical Sensitivities for the Bow-Shock Problem}
\label{section:num-method}
The solver used in this work to solve the bow-shock problem is a finite-volume solver on a Cartesian grid.
The time-independent conservation law in \eqref{eq:conservation-law-general} is replaced by its time-dependent analog in \eqref{eq:conservation-law-general-unsteady}, and a flux-differencing method is used to model the evolution of the solution $u$ and its accumulated tangent $\dot{u}$ until the numerically computed update to $u$ and $\dot{u}$ is sufficiently small.

We will solve the bow-shock problem on a square computational domain $\Omega \subset \bbR^2 = [x_{\mathrm{min}}, x_\mathrm{max}] \times [y_{\mathrm{min}}, y_\mathrm{max}]$.
The computational domain is divided into $N_x\times N_y$ rectangular cells, each labeled $C_{i,j}$, with $1<i<N_x$ and $1<j<N_y$.
At ``time" $t=0$, we compute, for each $C_{i,j}$, the cell-average value of some initial condition $u_0(x)$:
\begin{equation}
	\label{eq:cell-average-grid-values}
	U_{i, j}(0) = \reciprocal{\abs{C_{i, j}}}\int_{C_{i, j}} u_0(x)\,dx
\end{equation}

Conservative finite-volume solvers approximate the time derivative of cell-average values $U_{ij}$ using numerical fluxes $\hat{F}$ and $\hat{G}$:
\begin{equation}
	\label{eq:2d-update}
  \partial_t U_{i,j} = \frac{1}{\Delta x}\left(\hat{F}_{i-\onehalf}(U^n) - \hat{F}_{i+\onehalf}(U^n)\right) + \frac{1}{\Delta y}\left(\hat{G}_{j-\onehalf}(U^n) - \hat{G}_{j+\onehalf}(U^n)\right)
\end{equation}
The integration of $U_{i,j}$ from $t_n$ to $t_{n+1}$ can be done in numerous ways\cite{levequeFiniteVolumeMethods2002, levequeNumericalMethodsConservation2008}; the solver developed for this work uses explicit Euler time stepping with Strang splitting \cite{flemingEuler2D2026}.
The time derivative of the tangent variables $\dot{U}_{i,j}$ is computed by applying the chain rule with \AD:
\begin{equation}
	\label{eq:2d-update-tangent}
  \partial_t\dot{U}_{i,j} = \frac{1}{\Delta x}\left(\nabla_U\hat{F}_{i-\onehalf}(U) - \nabla_U\hat{F}_{i+\onehalf}(U)\right)\cdot\dot{U}_{i,j} + \frac{1}{\Delta y}\left(\nabla_U\hat{G}_{j-\onehalf}(U) - \nabla_U\hat{G}_{j+\onehalf}(U)\right)\cdot\dot{U}_{i,j}
\end{equation}
For certain choices of numerical fluxes, e.g., Lax-Friedrichs, $\hat{F}_{i+\onehalf}$ and $\hat{G}_{j+\onehalf}$, this result is exactly equivalent to performing a forward sensitivity analysis of \eqref{eq:conservation-law-general-unsteady} and then applying the finite volume method \eqref{eq:2d-update} to the new tangent variables.
The fully-discretized version of \eqref{eq:2d-update} and \eqref{eq:2d-update-tangent} are implemented via
\begin{gather}
	\begin{aligned}
		U_{i,j}^{\star} &= U_{i,j}^{n} + \frac{\Delta t}{2\Delta x}\left(\mathcal F_{i-\onehalf}(U^n) - \calF_{i+\onehalf}(U^n)\right)\\
		U_{i,j}^{\star\star} &= U_{i,j}^{\star} + \frac{\Delta t}{\Delta y}\left(\calG_{j-\onehalf}(U^\star) - \calG_{j+\onehalf}(U^\star)\right)\\
		U_{i,j}^{n+1} &= U_{i,j}^{\star\star} + \frac{\Delta t}{2\Delta x}\left(\calF_{i-\onehalf}(U^{\star\star}) - \calF_{i+\onehalf}(U^{\star\star})\right)
  \end{aligned}\label{eq:strang}\\
	\begin{aligned}
	\dot{U}_{i,j}^{\star} &= \dot{U}_{i,j}^{n} + \frac{\Delta t}{2\Delta x}\left(\nabla_{U}\calF_{i-\onehalf}(U^{n})\cdot\dot{U}^n_{i,j} - \nabla_{U}\calF_{i+\onehalf}(U^{n})\cdot\dot{U}^n_{i,j}\right)\\
	\dot{U}_{i,j}^{\star\star} &= \dot{U}_{i,j}^{\star} + \frac{\Delta t}{\Delta y}\left(\nabla_{U}\calG_{j-\onehalf}(U^{\star})\cdot\dot{U}^\star_{i,j} - \nabla_{U}\calG_{j+\onehalf}(U^{\star})\cdot\dot{U}^\star_{i,j}\right)\\
	\dot{U}_{i,j}^{n+1} &= \dot{U}_{i,j}^{\star\star} + \frac{\Delta t}{2\Delta x}\left(\nabla_{U}\calF_{i-\onehalf}(U^{\star\star})\cdot\dot{U}^{\star\star}_{i,j} - \nabla_{U}\calF_{i+\onehalf}(U^{\star\star})\cdot\dot{U}^{\star\star}_{i,j}\right)
\end{aligned}\label{eq:strang-update-tangent}
\end{gather}
As implemented, the tangent update makes use of vector-mode automatic differentiation to propagate $n_{\mathrm{seeds}}$ tangents through the simulation at minimal extra cost.
This means that, in practice, $\dot{U}$ is a $n_u \times n_{\mathrm{seeds}}$ matrix that is updated column-wise \cite{naumannArtDifferentiatingComputer2011}.
The time-stepping procedure for both $U$ and $\dot{U}$ is repeated until the convergence, which is determined by the size of the $L_1$ and $L_\infty$ norms of $U$ and $\dot{U}$.
% The well-known ``lag" between the convergence of the tangent via \AD and the solution $U$ delays the full convergence of the simulation.

Once the simulation reaches a steady state ($\Delta U \approx 0$), we can extract the position of the bow-shock $\Gamma(w)$ using \Cref{alg:canny-rh-filter} and compute its sensitivities to the initial parameters $\pdeparam$.

\subsection{Shock Detection}
\label{sec:shock-detection}
The bow-shock problem yields a steady-state configuration with exactly one shock curve $\Gamma(w)$.
Fujimoto et al. have proposed a method for identifying shocks that treats the pressure field $P(x, y)$ as an image, where the ``brightness" of each pixel is equal to the value of the pressure in the corresponding grid cell, and the oblique shock relations are used to select shock candidate cells \cite{fujimotoCannyEdgeDetectionRankineHugoniotconditionsUnified2019}.
A similar method is also employed in \cite{lecarosControl2DScalar2015}, but their test problem is simple enough that standard edge detection can be used to great effect.
We have slightly modified their Canny/Rankine-Hugoniot edge detection procedure that is performed on the pressure ``image" to identify shock cells.
Rather than using the known relationship for the Mach number ratio across an oblique shock as in \cite{fujimotoCannyEdgeDetectionRankineHugoniotconditionsUnified2019}, we use the Hugoniot energy relation \cite{andersonModernCompressibleFlow1982} to test for shock candidates:
\begin{equation}
	\label{eq:hugoniot-energy-relation}
	e^+-e^- = \frac{P^++P^-}{2}\left(\reciprocal{\rho^-}-\reciprocal{\rho^+}\right)
\end{equation}
This relation \eqref{eq:hugoniot-energy-relation} associates thermodynamic quantities on either side of a shock without requiring that the momentum vectors $\rho v^\pm$ be projected onto an estimate of shock normal, which proved more numerically robust than the Mach number relation in the original algorithm.
We have also lengthened the procedure to include a more precise estimation of the shock normal after identifying the shock cells in order to more accurately compute the shock sensitivity $\dot{\gamma}$ in \eqref{eq:shock-evolution-tangent-steady-state}.

\begin{algorithm}[H]
	\KwIn{Tolerances $TOL_{RH}, TOL_{STRENGTH}$}
	\KwIn{The pressure field $P_{ij}$}
	\KwResult{A list of marked cells $C_{ij}$ that contain shocks.}
	Estimate $\partial_xP_{ij}$ and $\partial_yP_{ij}$ using the Sobel operator\;
	\For{Every cell $C_{ij}$}
	{
		$\theta_{\mathrm{disc}, ij}, \Delta_{ij} \gets $ an approximation of the shock normal and neighbor cell offsets\;
		\If{$\norm{P_{ij}}$ is not maximal among the neighboring cells in direction $\theta_{ij}$}{
			Skip $C_{ij}$\;
		}
		$\alpha_1 \gets $ relative error in \eqref{eq:hugoniot-energy-relation} between the cell-average values in $C_{ij\pm\Delta}$\;
		$\alpha_2 \gets $ relative difference in the Mach number between the cell-average values in $C_{ij\pm\Delta}$\;
		\If{$\abs{\alpha_1} \leq TOL_{RH}$ and $\abs{\alpha_2} \leq TOL_{STRENGTH}$}{
		Mark $C_{ij}$ as containing a shock\;
		} 
	}
	\For{Every marked cell $C_{ij}$}
	{
		Apply \eqref{eq:shock-normal-direction} to find the direction of the shock normal $\hat{n}(w)$\;
	}
	To build a linear interpolation of the shock $\Gamma$ and its normals $\hat{n}$, pick some number of marked cells $C_{ij}$\;
	\caption{The shock-cell identification algorithm developed by Fujimoto et al. in \cite{fujimotoCannyEdgeDetectionRankineHugoniotconditionsUnified2019}.
  Instead of testing relative error in the Mach number across potential shocks, we test the relative error in the Hugoniot energy relation \eqref{eq:hugoniot-energy-relation}.
The tolerance $TOL_{RH}$ controls the maximum allowed error in \eqref{eq:hugoniot-energy-relation}.
$TOL_{STRENGTH}$ controls the minimum allowed jump size between cell averages, below which shock candidates are discarded.
Typical values for $TOL_{RH}$ and $TOL_{STRENGTH}$ are $0.4$ and $0.01$, respectively.}\label{alg:canny-rh-filter}
\end{algorithm}
\begin{figure}[H]
	\centering
	\includegraphics[width=0.75\textwidth]{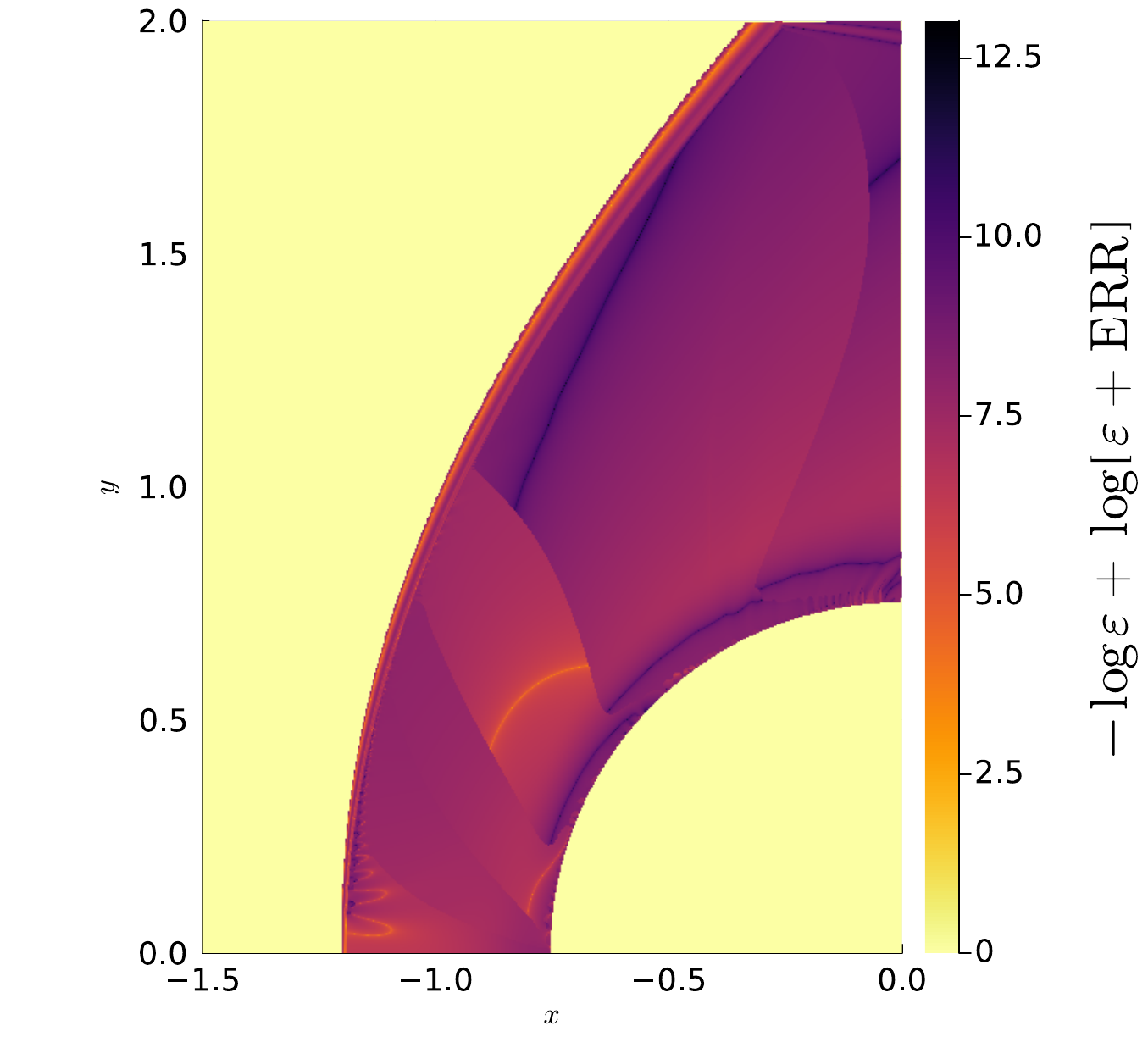}
	\caption{A log-scale plot of the relative error between the left and right-hand sides of \eqref{eq:hugoniot-energy-relation}.
  The acceptance threshold for a potential candidate cell in this figure is $7.60$, and any cell with a smaller log-error value is evaluated as a potential shock candidate.
After applying the edge-thinning and smoothness threshold, the shock front can be extracted and shock normals can be computed according to \eqref{eq:shock-normal-direction} See \cref{fig:bow-shock-example-shock-front}.}
	\label{fig:canny-rh-filter-result} 
\end{figure}

\subsection{Computing the Shock Normals}
% we need a way to argue that "far enough away" from the shock is C\Delta x ^ \alpha
% and then we need to look at the maximum norm convergence of the numerical method
% so we can play this FD game
\label{sec:shock-normals}
\Cref{alg:canny-rh-filter} produces a list of cells $C_{ij}$ that contain the shock.
It was sufficient to use the approximate gradient $\nabla_xP_{ij}$ to test for the presence of a strong shock in grid cell $C_{ij}$.
However, in order to compute the shock sensitivity $\dot{\gamma}$, we will need a more precise estimate of the shock normal than ``the direction of the approximate pressure gradient".
We can again use the Rankine-Hugoniot conditions to more precisely evaluate the value of the shock normal $\hat{n}(w)$.
The Rankine-Hugoniot conditions for the Euler equations describe the jump in the value of conserved quantities $u=(\rho, \rho v_1,\ldots,\rho v_d, \rho E)$ in the direction $\hat{n}(w)$ normal to a shock $\Gamma(w)$.
$u$ and $\calF_{\numeu}$ can be transformed from standard coordinates to shock-normal coordinates \cite{toroRiemannSolversNumerical2009}.
% see page 83 in my red book
\begin{equation}
	\label{eq:euler-equations-shock-normal}
	u_{\hat{n}} = 
	\begin{pmatrix} 
		1 & 0 & 0 & 0 \\
		0 & \hat{n}_x(w) & \hat{t}_x(w) & 0 \\
		0 & \hat{n}_y(w) & \hat{t}_y(w) & 0 \\
		0 & 0 & 0 & 1
	\end{pmatrix}^{-1}\begin{pmatrix}\rho\\ \rho v_1 \\ \rho v_2 \\ \rho E\end{pmatrix}
	=\begin{pmatrix}\rho \\ \rho v_{\hat{n}} \\ \rho v_{\hat{t}} \\ \rho E\end{pmatrix} \qquad \calF_{\numeu, \hat{n}}(u_{\hat{n}}) = \begin{pmatrix}
		\rho v_{\hat{n}} \\
		\rho v_{\hat{n}}\otimes v_{\hat{n}} + P(u) \\
		v_{\hat{n}}(\rho E + P(u))
	\end{pmatrix}
\end{equation}

After transformation to $u_{\hat{n}}$, applying \eqref{eq:rh-averaged-jacobian} and substituting each component of $F_{\hat{n}}$ yields $v_{\hat{t}}^- - v_{\hat{t}}^+ = 0$, which is a consequence of the fact that the shear velocities are Riemann invariants for $F$ \cite{samuelsAnalysisPropertiesShock1988, smollerShockWavesReaction1994}.
For the bow-shock problem, $d=2$, so the shock normal $\hat{n}(w)$ is a vector in $\bbR^2$ that can be computed from the angle $\theta$ between $\hat n$ and the $x$-axis:
\begin{equation*}
	\hat{n}(w) = R(\theta(w)) = \begin{pmatrix} \cos\theta & -\sin\theta \\ \sin\theta & \cos\theta \end{pmatrix}\begin{pmatrix}1 \\ 0\end{pmatrix}
\end{equation*}
With suitable choices of $U^+$ and $U^-$, the Rankine-Hugoniot condition for the velocity tangential to the shock reads
\begin{align}
	v_t^- = \begin{pmatrix} 0 & 1 \end{pmatrix}\left[R^{-1}(\theta(w))\begin{pmatrix}v_1^-\\v_2^-\end{pmatrix}\right] &= \begin{pmatrix} 0 & 1 \end{pmatrix}\left[R^{-1}(\theta(w))\begin{pmatrix}v_1^+\\v_2^+\end{pmatrix}\right] = v_t^+ \notag \\
	v_2^-\cos\theta-v_1^-\sin\theta &= v_2^+\cos\theta - v_1^+\sin\theta \label{eq:finding-shock-normal}
\end{align}
%The suitable choice of $U^-$ and $U^+$ to solve \eqref{eq:finding-shock-normal} can be made by following the arguments used by Herty et al. in \cite{hertyAlgorithmicDifferentiationHyperbolic2021} and Hüser in \cite[Chapter 6]{huserDiscreteTangentAdjoint2022}. 
Approximating the solution to the conservation law \eqref{eq:conservation-law-general} with a finite volume method, e.g., \eqref{eq:strang}, introduces artificial dissipation (or, for higher-order methods, dispersion) into the numerical solution.
These artificial effects cause the solution to be ``smeared" or ``smoothed" near discontinuities, even if the particular choice of $\hat{F}_{i+\onehalf}$ used in \eqref{eq:strang} corresponds to a high-resolution finite volume scheme \cite{hartenHighResolutionSchemes1983,levequeNumericalMethodsConservation2008}.
The numerically computed value of the solution near the shock may also contain oscillations or other numerical artifacts.
To avoid including these numerical artifacts in the computation of the shock normals and shock sensitivities, we will use the values of $U$ at the edge of the shock region, where the numerical solution is free of such artifacts.
\begin{definition}[Shock Region]
	\label{def:shock-region}
	For a choice of $C_r > 0$ and $\alpha > 0$, the shock region $(\Gamma, C_r, \alpha)$ is defined by
	\begin{equation*}
		(\Gamma, C_r, \alpha) = \left\{x\in\Omega\,|\, \norm{\oproj_{\Gamma(w^\star)} x} \leq C_r\left(\sqrt{\Delta x^2+\Delta y^2}\right)^\alpha\right\}
	\end{equation*}
	with the same choice of $w^\star$ as in \Cref{prop:nd-gtv}.
  The numerical solution $U$ must be pointwise convergent outside this region and remain bounded inside of this region as the diagonal length of a grid cell $\sqrt{\Delta x^2+\Delta y^2}\to0$.
  The numerical method used to solve the conservation law determines the possible values of $C_r$ and $\alpha$ \cite[Chapter 6]{huserDiscreteTangentAdjoint2022}. 
\end{definition}
 $U^\pm$ are taken as the values of the numerical solution $U$ precisely at the boundary of the shock region:
\begin{equation}
	\begin{gathered}
	x^\pm(w) = \Gamma(w) \pm \hat{n}(w) \cdot C_r\left(\sqrt{\Delta x^2+\Delta y^2}\right)^\alpha\\
	U^\pm(w) = U(x^\pm(w))
	\end{gathered}\label{eq:shock-with-interval-correction}
\end{equation}
Instead of choosing a piecewise linear or constant reconstruction for $U^\pm$, we will use a weighted, essentially non-oscillatory (WENO) reconstruction at the points $x^\pm$ to ensure that the values $U(x^\pm)$ are free of any $\mathcal{O}(1)$ oscillations \cite{casperFiniteVolumeHighOrderENO1993, shuEfficientImplementationEssentially1988}.
We will use these computed values along with \eqref{eq:finding-shock-normal} to solve for $\theta$ by finding
\begin{equation}
	\label{eq:shock-normal-direction}
	\theta = \argmin_\vartheta \left[\left(v_2^--v_2^+\right)\cos\vartheta + \left(v_1^+-v_1^-\right)\sin\vartheta\right]^2
\end{equation}

\subsection{Computing Numerical Generalized Tangent Vectors}
\label{section:compute-discrete-gtvs}
\Cref{alg:canny-rh-filter} is not differentiable with respect to the parameters $\pdeparam$.
Instead of attempting to directly differentiate \Cref{alg:canny-rh-filter} and solution to \eqref{eq:shock-normal-direction} with \AD, we will extend the discretization logic from Hüser and apply it to \eqref{eq:shock-evolution-tangent-steady-state} to calculate the shock sensitivities $\dot{\gamma}(w; \pdeparam, \dot{\pdeparam})$ \cite{huserDiscreteTangentAdjoint2022}. 

The same constant approximation used to compute the shock normals $\hat{n}(w)$ is also applied in the calculation of the shock sensitivity \eqref{eq:shock-evolution-tangent-steady-state}.
The analogues to the quantities in \eqref{eq:shock-evolution-tangent-steady-state} are
\begin{align}
	U_{\hat{n}}^{\pm} &= T_{\hat{n}}U(\Gamma(w) \pm \Delta\gamma\hat{n}(w))\\
	\nabla_xU_{\hat{n}}^{\pm} &= \nabla_xT_{\hat{n}}U(\Gamma(w) \pm \Delta\gamma\hat{n}(w))
\end{align}
and the discrete shock sensitivity $\dot\gamma_\mathrm{num}(w; \pdeparam, \dot\pdeparam)$ satisfies
\begin{equation}
	0 = \left(\nabla_{u_{\hat{n}}^-}\lambda_{\mathcal{A}_{F, \hat{n}}, k}\cdot\left[\dot{u}_{\hat{n}}^- + \nabla_xu_{\hat{n}}^-\cdot\dot{\gamma}_{\mathrm{num}}\hat{n}\right] + \nabla_{u_{\hat{n}}^+}\lambda_{\mathcal{A}_{F, \hat{n}}, k}\cdot\left[\dot{u}_{\hat{n}}^+ + \nabla_xu_{\hat{n}}^+\cdot\dot{\gamma}_{\mathrm{num}}\hat{n}\right]\right) \cdot \hat{n}(t, w)
	\label{eq:discrete-shock-evolution-tangent-steady-state}
\end{equation}

\begin{definition}[Numerical Broad Tangent]
	The numerical broad tangent of the numerical solution $U$ is 
\begin{equation}
	\label{eq:numerical-broad-tangent}
	\dot{U}_{\mathrm{broad}}(x;\pdeparam,\dot\pdeparam) = \begin{cases}
		0 & x \in (\Gamma, C_r, \alpha)\\
		\dot{U}_{ij}(x;\pdeparam,\dot\pdeparam) & \mathrm{otherwise}
	\end{cases}
\end{equation}
\end{definition}
Forcing the numerical broad tangent to zero near the shock avoids incorporating the Dirac $\delta$-like peaks that develop in the numerical tangent $\dot{U}_{ij}$ into the numerical generalized tangent\cite{hertyAlgorithmicDifferentiationHyperbolic2021, huserDiscreteTangentAdjoint2022}.

\begin{definition}[Numerical Generalized Tangent Vector]
	\label{prop:nd-num-gtv}
	Given the numerical solution $U_{ij}(x;\pdeparam)$ to the bow-shock problem, its numerical tangent $\dot{U}_{ij}(x;\pdeparam, \dot\pdeparam)$, a piecewise linear approximation to the shock $\Gamma(w;\pdeparam)$, and the associated shock sensitivities $\dot\gamma_{\mathrm{num}}(w;\pdeparam,\dot\pdeparam)$, the numerical generalized tangent of $U_{\mathrm{gen}}(x; \pdeparam,\dot\pdeparam)$ is
	\begin{equation}
		\label{eq:numerical-generalized-tangent-nd}
		\dot{U}_{\mathrm{gen}}(x;\pdeparam, \dot\pdeparam) = \dot{U}_{\mathrm{broad}}(x; \pdeparam, \dot\pdeparam) + \begin{cases} 
			-\Delta U(w^\star;\pdeparam)\cdot\mathcal X_{\left[0, \dot\gamma(w^\star)\right]}(\norm{\oproj_{\Gamma(w^\star)} x}) & \dot\gamma_{\mathrm{num}}(w^\star) \geq 0 \\
			+\Delta U(w^\star;\pdeparam)\cdot\mathcal X_{\left[\dot\gamma(w^\star), 0\right]}(\norm{\oproj_{\Gamma(w^\star)} x)} & \dot\gamma_{\mathrm{num}}(w^\star) < 0 \\ 
		\end{cases}
	\end{equation}
\end{definition}

The numerical shock sensitivities produced by \eqref{eq:shock-evolution-tangent-steady-state} are combined with the piecewise linear approximation of $\Gamma(w)$ produced by \Cref{alg:canny-rh-filter} and the associated normals $\hat{n}(w)$ produced by \eqref{eq:shock-normal-direction} according to the shock shift term in \Cref{prop:nd-gtv}.

\section{Numerical Experiments}
\label{section:num-experiments}
The method for the numerical evaluation of generalized tangent vectors developed in \Cref{section:compute-discrete-gtvs} was evaluated on an instance of the bow-shock problem.
The supersonic flow from the left is controlled by three parameters $\pdeparam = (\rho_\infty, M_\infty, T_\infty)$, which are the free-stream density, Mach number, and temperature.
The steady-state numerical solution to \eqref{eq:euler-eqns} was computed using both a purpose-built solver \cite{flemingEuler2D2026} and m-AIA, which is an implementation of the much more sophisticated Zonal Flow Solver \cite{instituteofaerodynamicsMAIA2024}.
Both codes rely on vector forward-mode \AD in order to accumulate full cell-average Jacobians $\dot{U}_{ij}$.
This vector-mode capability obviates the need to run a separate simulation for every dimension of the input perturbation, since the code can be used to numerically evaluate a full ``shock Jacobian" by choosing the Cartesian basis vectors for $\dot{\pdeparam}$. 

\subsection{The Need for High-Resolution Simulations}

\begin{figure}[H]
	\centering
	\begin{subfigure}{0.49\textwidth}
		\includegraphics[width=\textwidth]{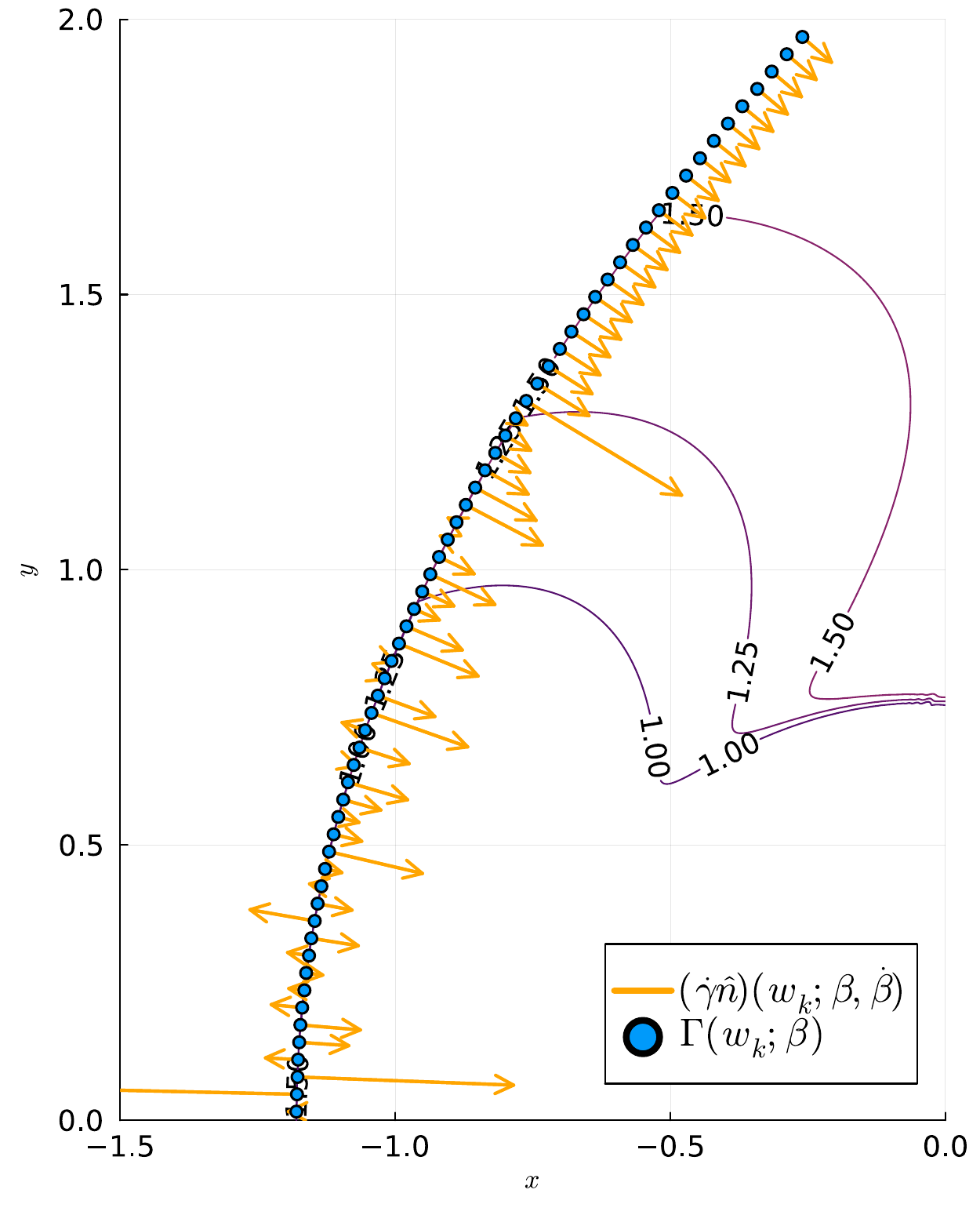}
		\caption{$\dot\gamma(w; \pdeparam_\infty, \left(0, 1, 0\right)^\intercal), \alpha = \frac{1}{2}, C_r = 1$. The solution was computed using the HLL-C solver.}\label{fig:euler2d-shock-sensitivity}
	\end{subfigure}
	\begin{subfigure}{0.49\textwidth}
		\includegraphics[width=\textwidth]{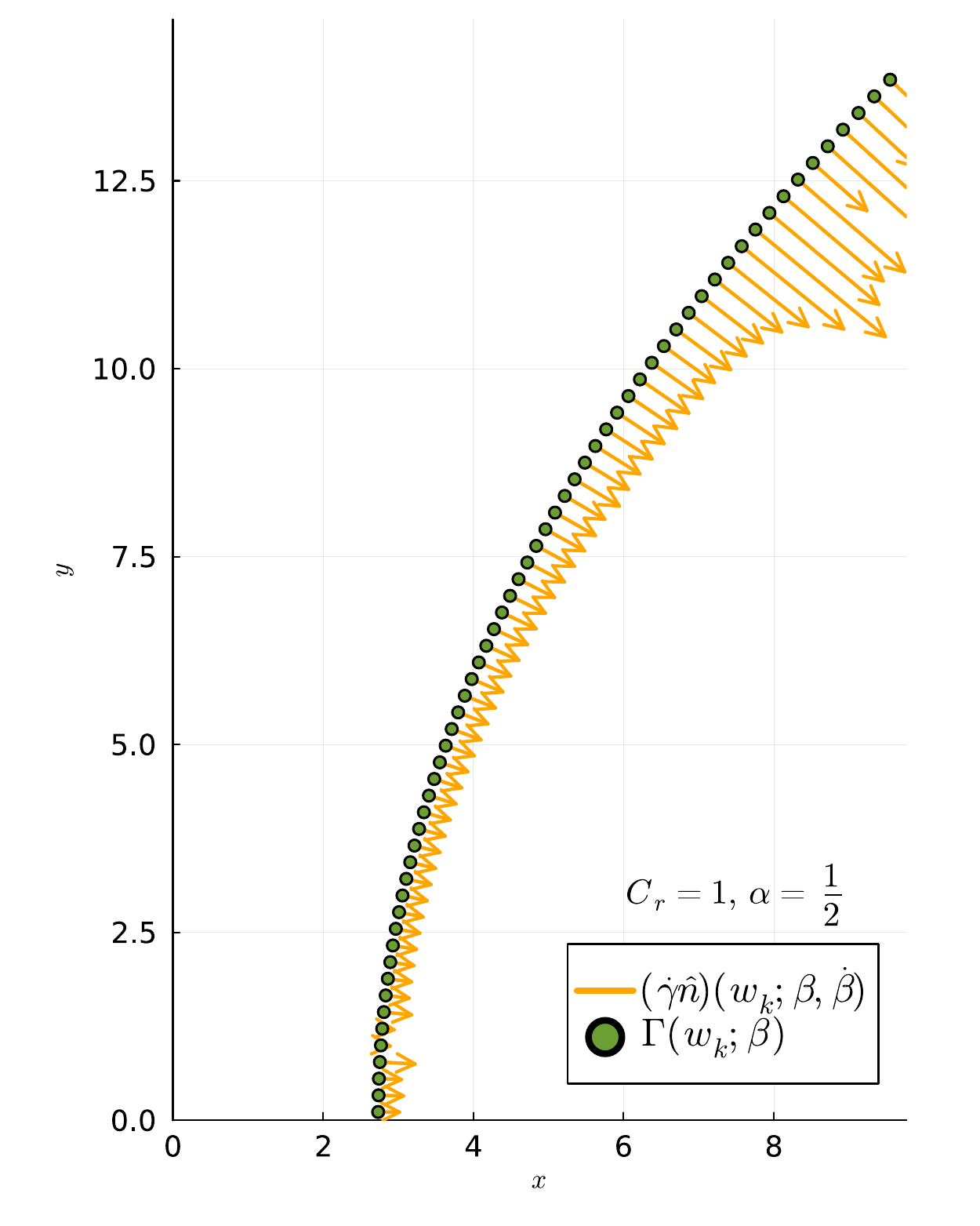}
		\caption{$\dot\gamma(w; \pdeparam_\infty, \left(0, 1, 0\right)^\intercal), \alpha = \frac{1}{2}, C_r = 1$, the solution was computed using the MAIA software.}\label{fig:maia-shock-sensitivity}
	\end{subfigure}
	\caption{The shock sensitivities $\dot{\gamma}$ with respect to the free-stream Mach number. \Cref{fig:euler2d-shock-sensitivity} and \Cref{fig:maia-shock-sensitivity} show a large qualitative difference in the behavior of the results as the grid resolution increases.}
	\label{fig:euler2d-maia-compare}
\end{figure}

Both codes rely on a dimensional splitting approach to solve conservation laws in two space dimensions, which introduces splitting error that is not present in the previous one-dimensional analyses in \cite{hertyAlgorithmicDifferentiationHyperbolic2021}.
\Cref{fig:euler2d-maia-compare} compares the shock sensitivities $\dot\gamma(w)\hat{n}(w)$ with respect to the free-stream Mach number computed with both codes.
The purpose-built code is limited to a maximum grid size of approximately $1000 \times 1000$, but grid sizes on the order of $10,000 \times 10,000$ are tractable with m-AIA.
At these resolutions, we notice that spurious oscillations in the cell-average values near the shock ruin the quality of the shock-sensitivity results on the coarser grid.
The computed values on the finer grid, however, match the qualitative assessment of Billig's empirical results: increasing the Mach number of the free-stream flow will push the shock closer to the blunt body \cite{billigShockwaveShapesSphericaland1967}.

In \Cref{fig:euler2d-shock-sensitivity}, we can see that small oscillations in the estimated value of $\lambda_{\mathcal{A}_{F, \hat{n}}, k}$, even when partially suppressed by a WENO approximation of $u^\pm$, strongly affect the sign and magnitude of the computed values of $\dot\gamma(w)\hat{n}{w}$.
This effect is (partially) mitigated by increasing the constant $C_r$, which naturally reduces the quality of any computed generalized tangent vector using the same choice of $C_r$ \cite[Section 6.6]{huserDiscreteTangentAdjoint2022}. 

\Cref{fig:maia-shock-sensitivity} shows that the roughly 10 times smaller grid size qualitatively improves the computed shock sensitivities.
The choice of $C_r$ has less impact on the quality of any estimate made using the generalized tangent and can be effectively tuned to maximize the accuracy of the computed generalized tangent.
The analysis done by Hüser in \cite[Section 8.3]{huserDiscreteTangentAdjoint2022} also clearly demonstrates that the grid size and relative orientation of the shock 

\subsection{Validating The Numerical Shock Sensitivity}

\begin{figure}[H]
	\centering
	\begin{subfigure}{0.49\textwidth}
		\includegraphics[width=\textwidth]{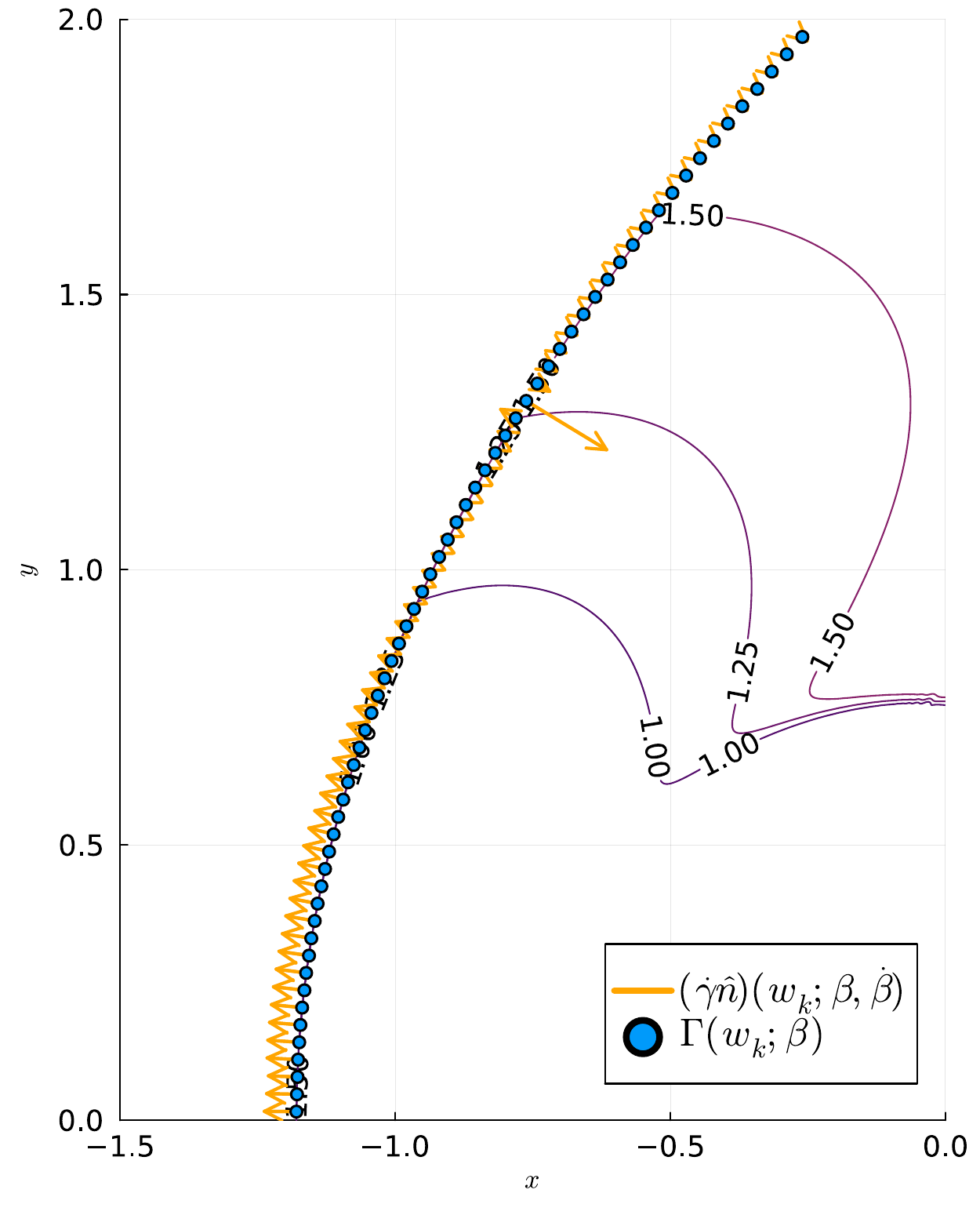}
		\caption{$\dot\gamma(w; \pdeparam_\infty, \left(1, 0, 0\right)^\intercal), \alpha = \frac{1}{2}, C_r = 1$}\label{fig:shock-sensitivities-rhoinf-cr1}
	\end{subfigure}
	\begin{subfigure}{0.49\textwidth}
		\includegraphics[width=\textwidth]{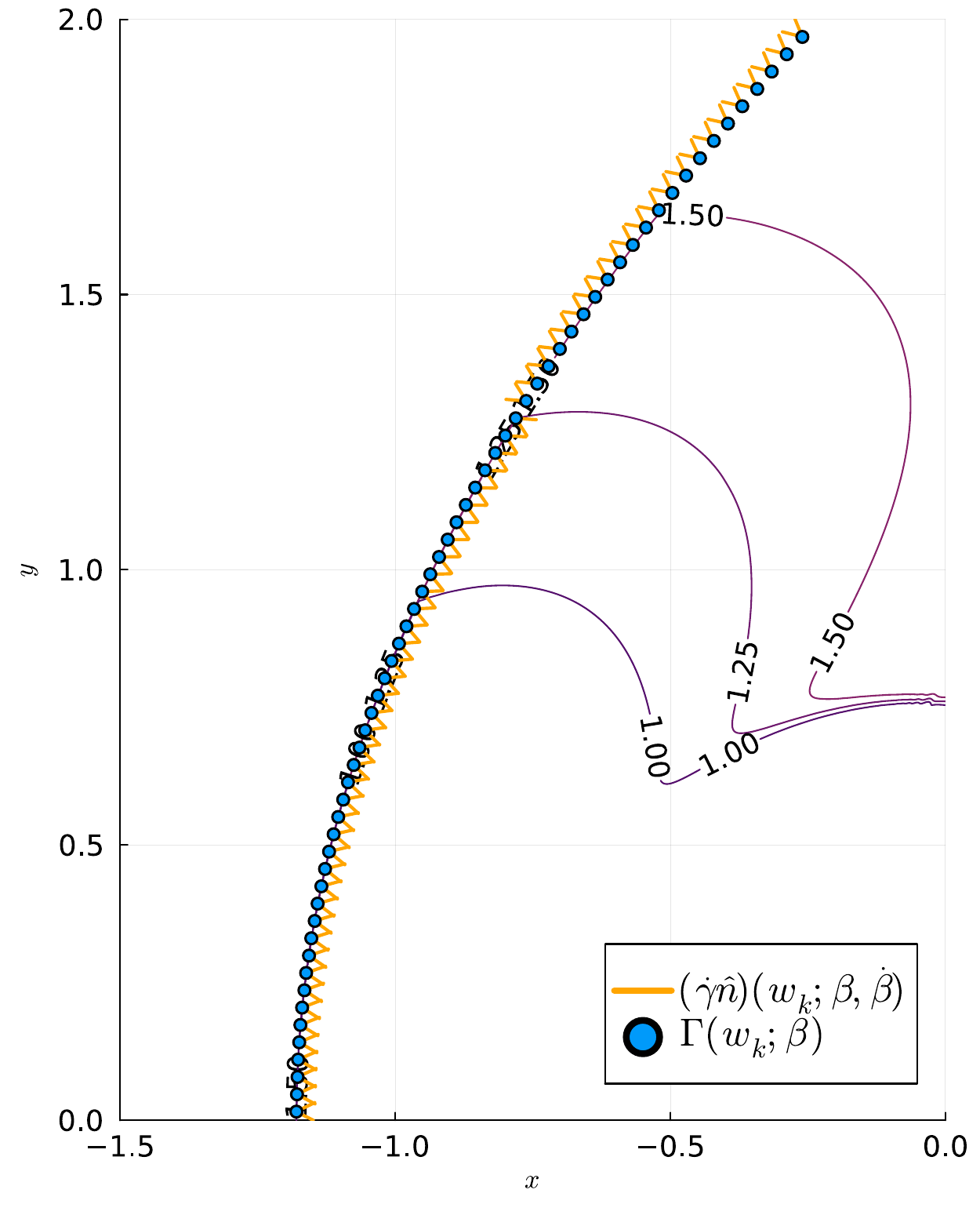}
		\caption{$\dot\gamma(w; \pdeparam_\infty, \left(0, 0, 1\right)^\intercal), \alpha = \frac{1}{2}, C_r = 1$}\label{fig:shock-sensitivities-Tinf-cr1}
	\end{subfigure}
	
	\begin{subfigure}{0.49\textwidth}
		\includegraphics[width=\textwidth]{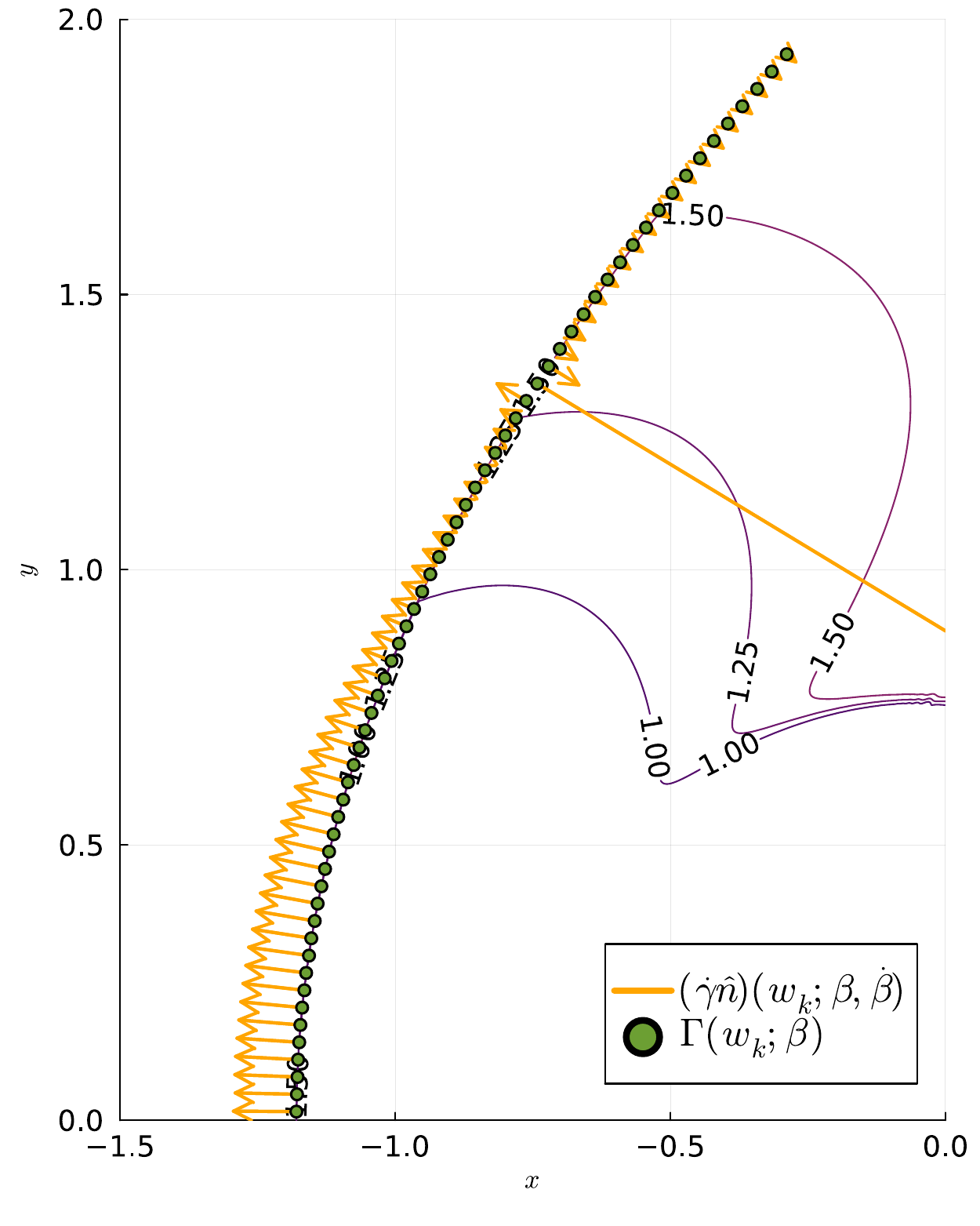}
		\caption{$\dot\gamma(w; \pdeparam_\infty, \left(1, 0, 0\right)^\intercal), \alpha = \frac{1}{2}, C_r = 2$}\label{fig:shock-sensitivities-rhoinf-cr2}
	\end{subfigure}
	\begin{subfigure}{0.49\textwidth}
		\includegraphics[width=\textwidth]{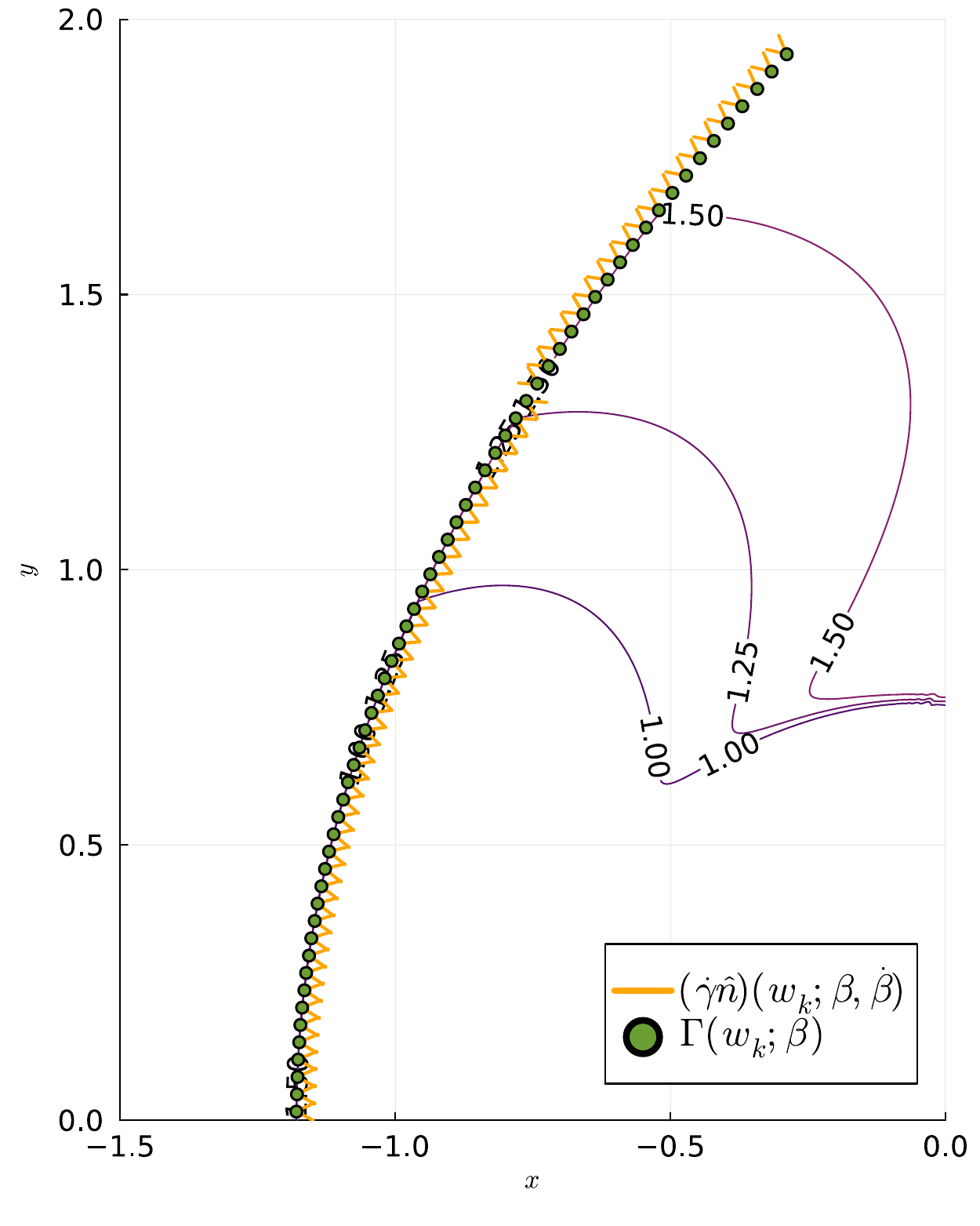}
		\caption{$\dot\gamma(w; \pdeparam_\infty, \left(0, 0, 1\right)^\intercal), \alpha = \frac{1}{2}, C_r = 2$}\label{fig:shock-sensitivities-Tinf-cr2}
	\end{subfigure}
	\caption{The shock sensitivities computed from \texttt{Euler2D} according to \eqref{eq:shock-evolution-tangent-steady-state} with respect to $\rho_\infty$ (\cref{fig:shock-sensitivities-rhoinf-cr1}, \cref{fig:shock-sensitivities-rhoinf-cr2}) and with respect to $T_\infty$ (\cref{fig:shock-sensitivities-Tinf-cr1}, \cref{fig:shock-sensitivities-Tinf-cr2}) are plotted in orange.
  Isolines of the mach number at $M=(1, 1.25, 1.50)$ are also marked. }
	\label{fig:shock-sensitivities-rhoinf-Tinf}
\end{figure}

Without an analytic solution for $\Gamma(w;\pdeparam)$, it is impossible to validate the shock sensitivities directly.
However, we can deduce from the nondimensionalized Euler equations that the choice of free-stream density and free-stream temperature should have no impact on the shock $\Gamma$.
\Cref{fig:shock-sensitivities-rhoinf-Tinf} shows that the numerical shock sensitivity with respect to the free-stream temperature is zero, which matches our expectation.

The numerical shock sensitivity computed with respect to the free-stream density deviates from our expectation in the strong shock region, but decreasing $C_r$ mitigates this problem.
%TODO maia simulations with rho inf as a free-stream parameter

%The nondimensionalized Euler equations have a constant dependence on the density and temperature scales, so we expect that the shock position depends on neither $\rho_\infty$ nor $T_\infty$.

\subsection{Validating The Numerical Generalized Tangent}

\begin{figure}[ht]
	\centering
	\includegraphics[width=\textwidth]{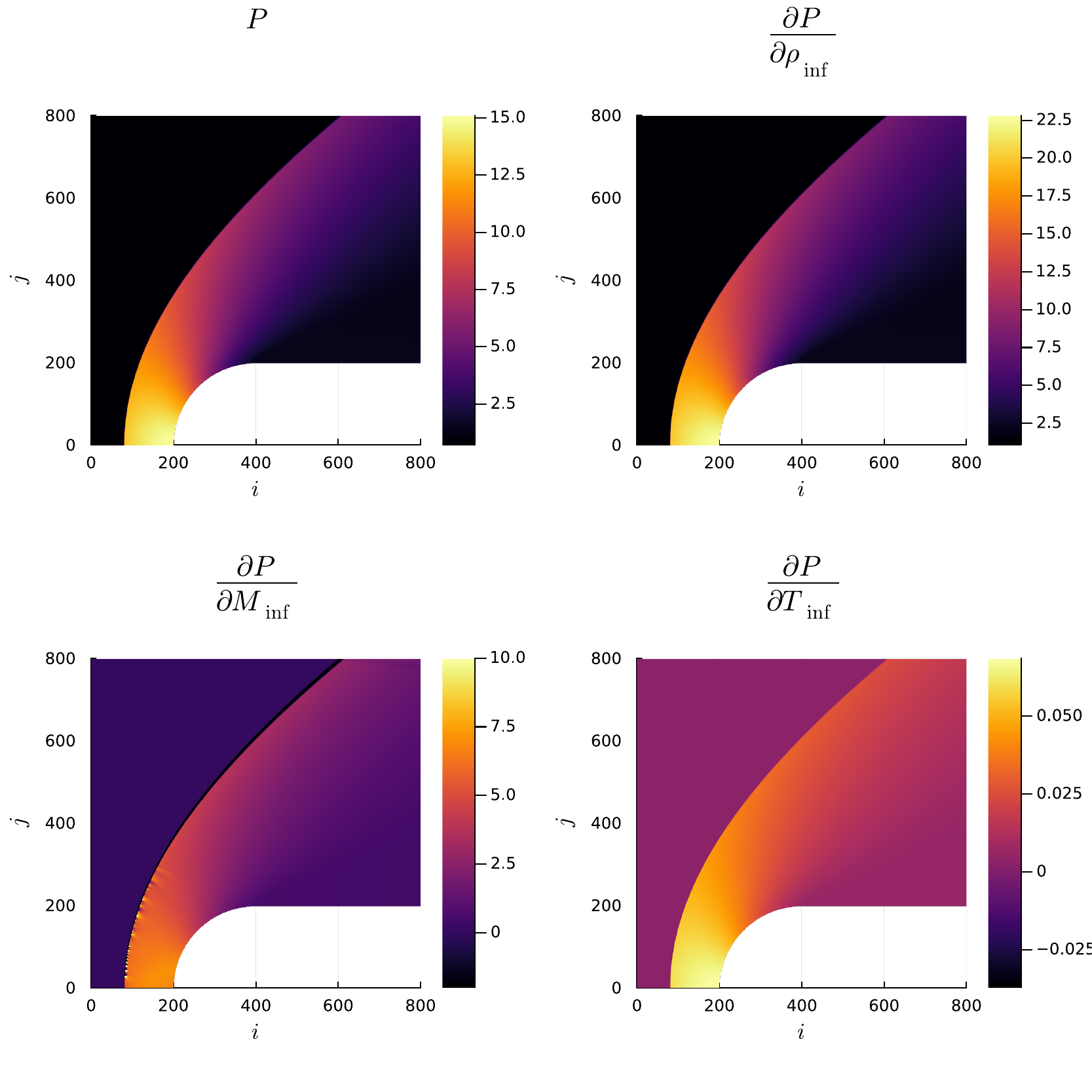}
  \caption{The expected steady-state behavior as $t\to\infty$ of the simulation set-up.
  A single detached bow-shock has formed.
Numerical artifacts are evident in the sensitivity of the pressure field to the free-stream Mach number, which are avoided in the GTV computation procedure \Cref{prop:nd-num-gtv} by forcing $\dot{U}_{\mathrm{broad}}$ to zero near the shock.}
	\label{fig:pressure-derivatives}
\end{figure}

\Cref{fig:pressure-derivatives} shows the partial derivatives of the pressure field with respect to each of the free-stream parameters $(\rho_\infty, M_\infty, T_\infty)$.
We can see in the plot for $\partial_MP$ that the value of the partial derivative oscillates near points where the shock is close to cell boundaries.
In order to prevent these oscillations from propagating through \eqref{eq:discrete-shock-evolution-tangent-steady-state}, we must choose $C_r$ large enough that these oscillations do not contribute to either the numerical broad tangent or the shock sensitivity.

\begin{figure}[ht]
	\centering
	\includegraphics[width=\textwidth]{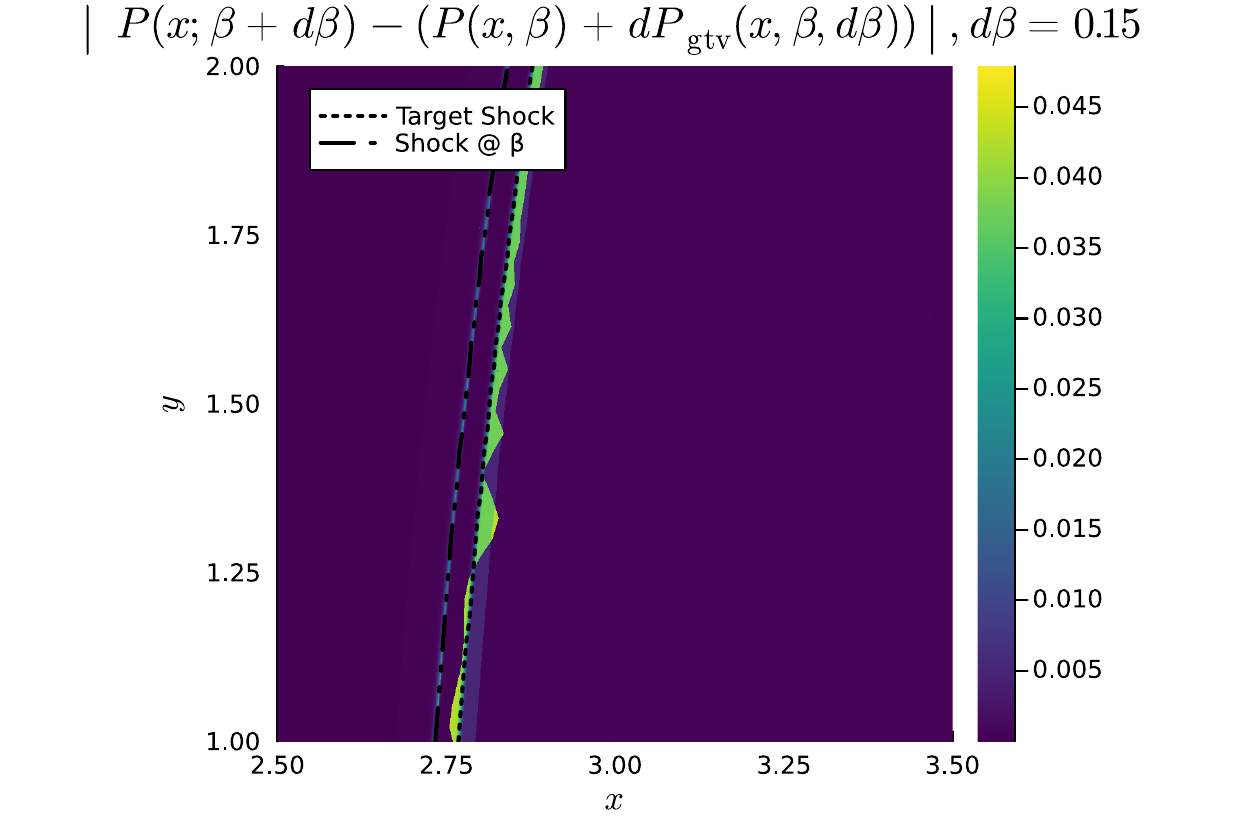}
	\caption{The absolute error between the pressure field at $M=5$ and the generalized tangent of the pressure field calculated at $M=4.85$ with $dM=0.15$.
  The convergence behavior of the $L_1$ norm of this value is shown in \Cref{fig:maia-gtv-slice-4-error}.}
	\label{fig:maia-P-slice-4-abserr}
\end{figure}

A valid numerical generalized tangent will satisfy \eqref{eq:good-taylor-expansion}.
In order to verify that this is the case, we have chosen a rectangular region that is roughly cut in half by the shock front, on which we will compute the generalized tangent expansion of the pressure field.
\Cref{fig:maia-P-slice-4-abserr} shows the absolute error between the pressure field at $M_\infty = 5$ and the generalized tangent expansion computed at $M_\infty = 4.85$ with $\dot\pdeparam = (0, 0.15, 0)$.
The shock front at $M_\infty = 5$ is not perfectly recreated by the expansion, and we can see the second source of error caused by the choice of $C_r$ and $\alpha$. 

\begin{figure}[ht]
	\centering
	\includegraphics[width=\textwidth]{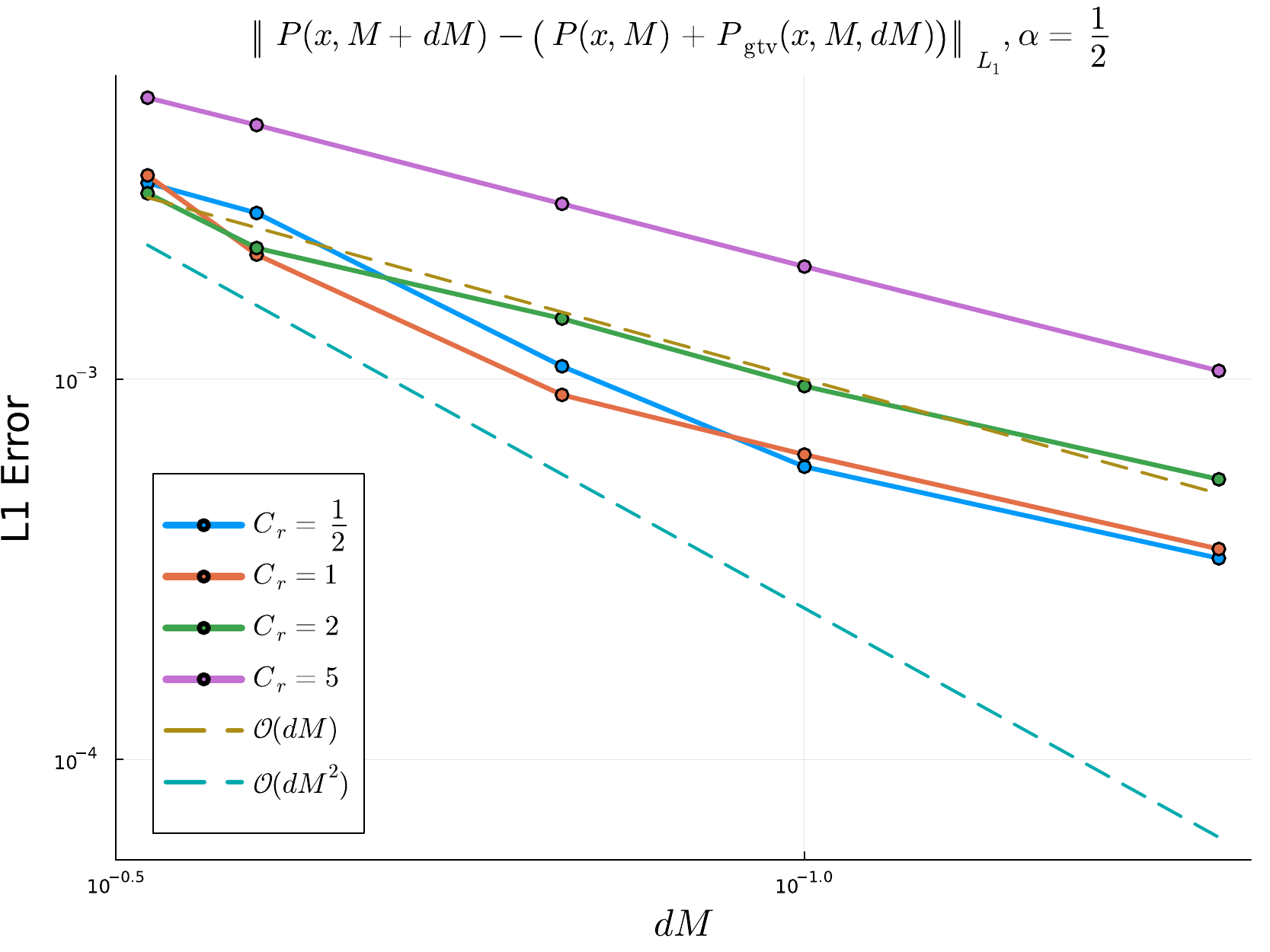}
	\caption{The convergence behavior of the $L_1$ error between the pressure field at $M=5$ and its generalized tangent $P+\dot{P}_{\mathrm{gtv}}$ evaluated at $M-dM$.
  The choice of $C_r$ affects the threshold at which the dominating error source changes from the shock shift to the numerical broad tangent.
When the shock shift is the dominant source of error, the generalized tangent expansion is 2nd-order accurate, but this changes to 1st-order when the error introduced by the numerical broad tangent dominates.}
	\label{fig:maia-gtv-slice-4-error}
\end{figure}

\Cref{fig:maia-gtv-slice-4-error} shows the $L_1$ norm of the error field depicted in \Cref{fig:maia-P-slice-4-abserr} at different choices of $\dot\pdeparam$ and $C_r$.
The choice of $C_r$ controls the lower bound of error caused by the numerical broad tangent, and when $C_r$ is small enough, we observe second-order convergence of the generalized tangent expansion in the $L_1$ norm. 

\section{Conclusions}

Computing the sensitivity of flows governed by hyperbolic partial differential equations remains challenging because the flows themselves can contain discontinuities.
This precludes the global existence of any classical differential in $L^p$-space, but the generalized tangent vectors introduced in \cite{bressanVariationalCalculusDiscontinuous1995} are a suitable differential for these flows in one space dimension.
Previous work \cite{hertyAlgorithmicDifferentiationHyperbolic2021} provided a numerical method for computing generalized tangent vectors of one-dimensional, time-dependent solutions to hyperbolic PDEs.

This work extends the analytic framework for generalized tangent vectors to spatially $n$-dimensional, steady-state solutions to hyperbolic PDEs.
The dimensional-splitting approach described in \cite[Section 8.3]{huserDiscreteTangentAdjoint2022} was rejected.
Instead, a transformation to shock-normal coordinates was introduced, which allows the direct extension of the one-dimensional analytic framework to a higher-dimensional, steady-state problem.
It has been successfully demonstrated that this extension to a higher-dimensional problem recovers the correct order-of-accuracy of a Taylor expansion of the flow at different parameter values. 

The bow-shock problem was chosen as a relevant example to demonstrate the computation of numerical generalized tangent vectors in multiple dimensions.
A purpose-built finite volume solver was compared against m-AIA \cite{instituteofaerodynamicsMAIA2024}.
It was observed that to obtain sensible generalized tangent vectors, the numerical method used to solve the hyperbolic PDE must have a very fine spatial grid resolution.
This indicates that standard numerical techniques, such as adaptive grid refinement, ought to be implemented in order to obtain generalized tangents in a palatable amount of compute time.
Both the purpose-built code and m-AIA use vector-mode \AD to compute the numerical broad tangent, and both codes are therefore capable of computing full-size shock gradients with minimal extra compute cost.
Both the demonstrator code and m-AIA rely on a dimensional-splitting approach for evaluating two- and three-dimensional flows, and the consequential introduction of the dimensional splitting error was proposed as the justification for the necessary fine grid resolution.

In the broader context of differentiable programming, the successful computation of generalized tangents for higher-dimensional problems is an important step towards the use of \AD to perform optimization-driven design or to solve machine learning problems in contexts where the behavior of a discontinuous flow is relevant, such as in aircraft engine or spacecraft design.

\newpage
\printbibliography

\section*{Acknowledgements}
This work has been supported by the Deutsche Forschungsgemeinschaft (DFG, German Research Foundation) under HE5386/25-1, SCHR309/82-1, und NA487/10-1:  Differenzierbare Programmierung für Strömungen mit Diskontinuitäten (513718742).

\appendix

% \section{Software}
% \label{appx:software}
% \begin{algorithm}[H]
% 	\KwIn{Initial parameters $\pdeparam \in \bbR^{n_\pdeparam}$ and an initial condition $u_0(x; \pdeparam)$.}
% 	\KwIn{A computational domain and appropriate boundary conditions (fixed, extrapolation, or non-penetrating).}
% 	\KwResult{A numerical approximation to the solution to the bow-shock problem $u(x; \pdeparam)$ and its broad tangent $\dot{u}_{\mathrm{broad}}$}
% 	$U^0_{i,j} \gets \int_{C_{i,j}}u_0(x; \pdeparam)\,dx$\;
% 	$\dot{U}^0_{i,j} \gets \int_{C_{i,j}}\nabla_\pdeparam u_0(x; \pdeparam)\,dx$\;
% 	\For{Every cell $C_{ij}$}
% 	{
% 		Apply \eqref{eq:strang} and \eqref{eq:strang-update-tangent} to $U_{i,j}$ and $\dot{U}_{i,j}$\;
% 		\If{$\norm{U^{n+1}-U^{n}}_{L_1} < TOL_u$ and $\norm{\dot{U}^{n+1}-\dot{U}^{n}}_{L_1} < TOL_{\dot{u}}$}{
% 			Terminate the simulation\;
% 		}
% 	}
% 	\caption{The artificial time stepping procedure used to find the solution to the bow-shock problem.}\label{alg:artificial-time-stepping}
% \end{algorithm}

\end{document}